\documentclass[12pt,a4paper]{article}
\usepackage[T1]{fontenc}
\usepackage[utf8]{inputenc}
\usepackage[english]{babel}
\usepackage{amsmath,amssymb,amsthm}

\allowdisplaybreaks[1]
\newtheorem{theorem}{Theorem}[section]
\newtheorem{lemma}[theorem]{Lemma}
\newtheorem{corollary}[theorem]{Corollary}
\newtheorem{proposition}[theorem]{Proposition}
\theoremstyle{remark}
\newtheorem{remark}[theorem]{Remark}
\renewcommand{\proofname}{Proof}

\makeatletter
\renewenvironment{proof}[1][\proofname]{%
  \par\pushQED{\qed}\normalfont
  \topsep6\p@\@plus6\p@\relax
  \trivlist
  \item[\hskip\labelsep\itshape #1\@addpunct{:}]\ignorespaces
}{%
  \popQED\endtrivlist\@endpefalse
}
\makeatother

\newcommand{\CC}{\mathbb C}
\newcommand{\PP}{\mathbb P}

\newcommand{\ord}{\operatorname{ord}}
\newcommand{\supp}{\operatorname{supp}}
\newcommand{\id}{\operatorname{id}}

\title{Associativity, Distributivity, and Analytic Complexity}
\author{V. K. Beloshapka}
\date{December 2026}

\begin{document}
\maketitle

\begin{abstract}
We study associative analytic functions of two variables and distributive pairs.
We show that every weakly associative function admits a singular conjugation to
addition in the sense of compatible analytic germs. In particular, its analytic
complexity is one.

For globally meromorphic associative functions, we establish rationality and
M\"obius conjugacy to either addition or multiplication. In the algebraic case,
we distinguish additive, multiplicative, and elliptic types; a criterion in terms
of periods and poles of Abelian differentials is given, and elliptic classes are
described up to isogeny.

Local two-sided distributive pairs with a common idempotent are classified without
assuming associativity. We also obtain a complete list of normal forms for globally
meromorphic two-sided distributive pairs without assuming associativity or the
existence of a common idempotent. In both settings classified here, exactly two
analytic complexity profiles occur: $(1,1)$ and $(2,1)$.
\end{abstract}

\section*{Introduction}

Unless otherwise specified, a {\it function of two variables} will mean an analytic (possibly multivalued) function $F(x,y)$ that depends essentially on both variables, i.e., $F_x\not\equiv0$ and $F_y\not\equiv0$. This property is preserved under analytic continuation (the {\it principal class}). We regard a function of two variables as a binary operation on complex numbers and formulate associativity of a function and distributivity of a pair of functions.

The existence of associative functions of analytic complexity greater than one was posed as a question in \cite[Question~13]{Beloshapka2025Sib}; Proposition~12 of that paper also considers associativity of functions of complexity one. Distributive pairs were also studied in \cite{Beloshapka}. We use the notion of analytic complexity as defined in \cite{Beloshapka2007} and \cite{Beloshapka2016}.

We first show that weak associativity implies conjugacy to addition and, in particular, membership in the first complexity class. We then study the uniqueness of the additive representation and the resulting affine monodromy. Reduction to addition does not automatically imply associativity of the reverse construction: a counterexample is given.

For two-sided distributive pairs of globally meromorphic functions of two variables, we establish a complete list of normal forms under M\"obius changes of a single coordinate, without assuming associativity or the existence of a common idempotent. The main tool is the Lie algebra of infinitesimal symmetries of the first operation, whose dimension is at most two; if that operation has a pole, it is rational. The proof uses a lemma on semiconjugacies of entire functions based on a classical theorem in holomorphic dynamics. In particular, in the globally meromorphic setting, the distributing operation is always rational and has complexity one, whereas the operation over which it distributes has complexity at most two. The complete classification of arbitrary multivalued distributive pairs remains open.

\section{General analytic setting. Conjugations}\label{sec:general}

{\it Associativity and analytic elements.}
 For single-valued functions, the associativity condition is written as
\begin{equation}\label{eq:assoc}
 F(F(x,y),z)=F(x,F(y,z)).
\end{equation}
For globally meromorphic functions, it suffices to impose it on a nonempty open set on which both compositions are well-defined and holomorphic; meromorphic continuation of the compositions to all of $\CC^3$ is not assumed.

As usual, a complete (multivalued) analytic function means a class of holomorphic germs connected by analytic continuation along paths through finite regular points. For a function of two variables $F$, we may work on the connected Riemann domain of its germs over $\CC^2$, deleting the analytic set $F_xF_y=0$. The complement of this set is connected. Poles and branching are regarded as singularities of continuation, but calculations take place in regular germs.

In the multivalued case, weak associativity means that there exist four germs $P,Q,R,S$ of the same complete function $F$ such that
\begin{equation}\label{new:four}
 R(P(x,y),z)=S(x,Q(y,z))
\end{equation}
on a nonempty open set.

If there exists $e \in \mathbf{C}$ such that $F(e,e)=e$, we call $e$ an {\it idempotent}. The existence of an idempotent is not part of the associativity condition.

In the particular case of conjugation to addition, singular conjugation is understood as an identity of regular germs
\[
 F(x,y)=h_3^{-1}(h_1(x)+h_2(y)),
\]
where $h_1,h_2,h_3$ are germs of \emph{one and the same} complete analytic function of one variable $h$, together with the simultaneous analytic continuations of this identity. The indices designate branch choices rather than independent functions. Unlike an ordinary biholomorphic change of coordinate, this does not imply global invertibility of $h$ or automatically define a group action on the space of all complete functions. In particular, equality for arbitrary independently chosen branches is not implied.

{\it Distributivity of a pair.}
For two operations $F,G$, we distinguish right and left distributivity of $G$ over $F$:
\begin{align}
 G(F(x,y),z)&=F(G(x,z),G(y,z)),\tag{R}\label{distlocal-R}\\
 G(z,F(x,y))&=F(G(z,x),G(z,y)).\tag{L}\label{distlocal-L}
\end{align}
In the multivalued setting, each equality means an identity of the corresponding compatible germs of the complete functions $F,G$. Compatibility within each composition tree is required; equality of sets of all independently chosen values is not assumed. In the principal class, none of the four partial derivatives $F_x,F_y,G_x,G_y$ vanishes identically. Below, the complete classification of pairs is carried out for local holomorphic and the specified globally meromorphic laws; for arbitrary multivalued pairs, we merely pose the problem.

\vspace{3ex}

{\it Gauge transformations and diagonal conjugation.}
In \cite{Beloshapka2016}, the gauge pseudogroup
\[
 F(x,y)\longmapsto \chi^{-1}\bigl(F(\varphi(x),\psi(y))\bigr).
\]
is used. The main transformation in the present work is its diagonal restriction
\[
 F^h(x,y)=h^{-1}\bigl(F(h(x),h(y))\bigr),\qquad
 G^h(x,y)=h^{-1}\bigl(G(h(x),h(y))\bigr).
\]
For locally invertible single-valued changes on compatible domains, it preserves associativity and both distributive laws, since $h$ and $h^{-1}$ cancel in the inner compositions. In particular, for germs with common idempotent 0 we require $h(0)=0$, $h'(0)\ne0$. Independent gauge transformations preserve analytic complexity, but not necessarily associativity: $x+2y$ is gauge-equivalent to addition but is not associative.

In the singular case, $h$ and its inverse germs may be multivalued. Conjugation means the existence of an identity of regular germs of the above form in which all occurrences of $h$ belong to one complete function, together with simultaneous continuation. To transport a functional identity through such a conjugation, intermediate germs must be compatible and cancellations of $h\circ h^{-1}$ must be valid. This is neither a statement about arbitrary branches nor an ordinary global group action. In the general multivalued setting, we speak of the existence of a singular conjugation without claiming that it defines an equivalence relation on the space of all complete functions. In particular, the existence of an additive representation alone does not imply weak associativity (Proposition~\ref{ext:counter}).

\section{Invariant forms, additive coordinates, and the first complexity class}

{\it Membership in the first complexity class and continuation of coordinates}

\begin{lemma}\label{new:complexity}
Weak associativity implies analytic complexity one: at every generic regular germ of $F$, there exist invertible one-variable germs $g_1,g_2,g_3$ such that
\begin{equation}\label{new:three}
 g_3(F(x,y))=g_1(x)+g_2(y).
\end{equation}
\end{lemma}
\begin{proof}
For any germ $H$, set $r_H=H_x/H_y$. Differentiating \eqref{new:four} with respect to $x,y$ and dividing yields $r_S(x,Q(y,z))=r_P(x,y)Q_y(y,z)$, where $Q_y$ denotes differentiation with respect to the first argument of $Q(y,z)$. Logarithmic differentiation with respect to $x$, followed by differentiation with respect to $z$, shows that $(\log r_S)_{xy}=0$ at a generic point. The equivalent differential identity $r_S(r_S)_{xy}-(r_S)_x(r_S)_y=0$ extends to all germs of $F$ after denominators are cleared. This is the complexity-one criterion of \cite{Beloshapka2007}. Indeed, $r_F=A(x)B(y)$; taking primitives $g_1'=A$ and $g_2'=1/B$ expresses $F$ as a function of the sum $g_1+g_2$, and locally inverting this function gives $g_3$. All derivatives are nonzero at the chosen point.
\end{proof}

Proposition~3 of \cite{Beloshapka2016} establishes uniqueness of the complexity-one representation up to affine normalization. In the notation of \eqref{new:three}, any other triple has the form $ag_1+b_1,ag_2+b_2,ag_3+b_1+b_2$, $a\ne0$. A direct proof is obtained by dividing the corresponding differentiated identities: the three ratios of derivatives are equal and hence constant.

Differentiating \eqref{new:three} gives three local germs of differential forms
\[
 \omega_i=g_i'(t)\,dt,\qquad
 F^*\omega_3=\pi_1^*\omega_1+\pi_2^*\omega_2,
\]
where $\pi_1,\pi_2$ are the argument projections. In coordinates, this means $g_3'(F)F_x=g_1'(x)$ and $g_3'(F)F_y=g_2'(y)$. At this stage these are three local forms; identifying them as germs of one complete function is the task of the next section. Affine uniqueness of the coordinates implies uniqueness of the triple of forms up to a common nonzero constant factor.

\begin{lemma}[Continuation of the triple]\label{new:transport}
Along any path of regular germs of $F$ on which $F_xF_y\ne0$, the coordinates in \eqref{new:three} can be simultaneously analytically continued along the three projected paths $x,y,z=F(x,y)$, preserving the identity. In particular, for two such germs, coordinates with the same index can be chosen to belong to one complete function of that index.
\end{lemma}
\begin{proof}
Cover the compact parametrized path by a finite chain of small coordinate polydiscs, on each of which a representation \eqref{new:three} exists; adjacent representations describe the same germ of $F$ at a common regular point. Near that point their coordinates differ only by a common affine normalization with two compatible constants. Apply this normalization to the new triple so that its germs agree with the germs already continued. Repeating this along the chain gives analytic continuation of the three one-variable functions themselves, not merely continuation of their equivalence classes modulo affine transformations.
\end{proof}

{\it The single-valued meromorphic case: the domain of finite holomorphic values.}
Now suppose $F\in\mathcal{M}(\CC^2)$ is weakly associative. Denote by
\[ H=\{(x,y)\in\CC^2: F\text{ is holomorphic and finite near }(x,y)\} \]
the domain of finite holomorphic values of $F$.

\begin{lemma}\label{lem:domain}
The domain $H$ is connected. If $b\in\mathcal{M}(\CC)$ and $F$ is nonconstant, then $b\circ F$ is meromorphic on $H$. Hence a meromorphic identity on $H$ that holds on a nonempty open subset extends to all of $H$.
\end{lemma}

\begin{proof}
The set $S=\CC^2\setminus H$ is a proper complex analytic subset: it is the support of the polar divisor of $F$, including its indeterminacy points. This follows from the local representation of a meromorphic function as a reduced quotient of holomorphic functions.

Take distinct points $p,q\in H$ and the complex affine line $L$ through them. Since $p\notin S$, the line $L$ is not contained in $S$. Consequently, $L\cap S$ is a closed discrete subset of $L\simeq\CC$. Its complement is connected and joins $p$ to $q$ by a path in $H$. Thus $H$ is connected.

Near any finite argument, $b$ is a quotient of holomorphic functions. Substituting the holomorphic function $F$ gives a meromorphic function on $H$. The denominator cannot vanish identically on an open set because the nonconstant holomorphic function $F$ is an open mapping. The final assertion is the identity theorem for meromorphic functions on a connected domain.
\end{proof}

{\it A global invariant form and its primitive}

\begin{theorem}\label{thm:form}
Suppose $F\in\mathcal{M}(\CC^2)$ is weakly associative. Then there exists a nonzero function $a\in\mathcal{M}(\CC)$, unique up to a nonzero constant factor, for which the following meromorphic identities hold on $H$:
\begin{equation}\label{eq:invariant}
 a(F(x,y))F_x(x,y)=a(x),\qquad
 a(F(x,y))F_y(x,y)=a(y).
\end{equation}
\end{theorem}

\begin{proof}
Set $p=F_x$, $q=F_y$, $r=p/q$. Differentiating \eqref{eq:assoc} with respect to $x,y,z$ gives, on the original domain of composition,
\begin{align}
 p(F(x,y),z)p(x,y)&=p(x,F(y,z)),\label{eq:dx}\\
 p(F(x,y),z)q(x,y)&=q(x,F(y,z))p(y,z),\label{eq:dy}\\
 q(F(x,y),z)&=q(x,F(y,z))q(y,z).\label{eq:dz}
\end{align}
We may choose a generic point of the original open set and shrink its neighborhood so that the functions by which we divide do not vanish. None of these functions vanishes identically, by the essential dependence of $F$ on both variables and the openness of the relevant substitution maps. Dividing yields
\begin{align}
 r(x,F(y,z))&=r(x,y)p(y,z),\label{eq:r1}\\
 r(F(x,y),z)&=\frac{r(y,z)}{q(x,y)}.\label{eq:r2}
\end{align}

Choose generic $x_0,y_0,z_0$ so that $z\mapsto F(y_0,z)$ is locally invertible. Applying \eqref{eq:r1} to $x$ and $x_0$ gives
\[
 \frac{r(x,F(y_0,z))}{r(x_0,F(y_0,z))}
 =\frac{r(x,y_0)}{r(x_0,y_0)}.
\]
Local invertibility implies that the ratio $r(x,t)/r(x_0,t)$ is independent of $t$ on some open set. Hence $r(x,y)=A(x)B(y)$ there. We may take
\[
 A(x)=\frac{r(x,y_0)}{r(x_0,y_0)},\qquad B(y)=r(x_0,y).
\]
Generic slices of the meromorphic function $r$ define meromorphic functions on all of $\CC$. The identity theorem gives
\begin{equation}\label{eq:separation}
 r(x,y)=A(x)B(y)
\end{equation}
as an identity of meromorphic functions on $\CC^2$.

Substituting \eqref{eq:separation} into \eqref{eq:r1} gives $p(y,z)=B(F(y,z))/B(y)$ on an open set of pairs $(y,z)$. Substitution into \eqref{eq:r2} gives $q(x,y)=A(y)/A(F(x,y))$ on an open set of pairs $(x,y)$. \emph{These two open sets need not intersect initially.} However, by Lemma~\ref{lem:domain} each identity separately extends to the entire connected domain $H$. Renaming variables, we have on the same domain
\begin{equation}\label{eq:pq}
 p(x,y)=\frac{B(F(x,y))}{B(x)},\qquad
 q(x,y)=\frac{A(y)}{A(F(x,y))}.
\end{equation}

We may now legitimately deduce from $p_y=q_x$ and \eqref{eq:pq} that
\[
 \frac{B'(F)A(y)}{B(x)A(F)}
 =-\frac{A(y)A'(F)B(F)}{A(F)^2B(x)},
\]
that is, $(AB)'(F)=0$. Nonconstancy of $F$ and openness of its image imply $A(t)B(t)=c\in\CC^*$. On the other hand, comparing \eqref{eq:separation} with the quotient of the two formulas in \eqref{eq:pq} gives
\[
 A(F)B(F)=A(x)B(x)A(y)B(y).
\]
Hence $c=c^2$, so $c=1$. Thus $B=1/A$, and \eqref{eq:pq} becomes \eqref{eq:invariant} with $a=A$.

If $\widetilde a$ is another such function, the ratio $m=\widetilde a/a$ satisfies, on a generic regular domain,
\[
 m(F(x,y))=m(x)=m(y).
\]
Independence of $x,y$ implies that $m$ is constant, and this equality then extends meromorphically to $\CC$.
\end{proof}

\begin{remark}\label{rem:composition}
The function $a$ is globally meromorphic on $\CC$, and identities \eqref{eq:invariant} have been proved on the entire domain $H$. Before examining the poles of $F$, we do not claim that the formal composition $a\circ F$ is initially defined as an element of $\mathcal{M}(\CC^2)$: for transcendental $a$, composing with a pole could create a nonremovable singularity. Continuation to $H$ does not require continuation of the triple compositions in the associativity condition.
\end{remark}

\begin{corollary}[Local additive coordinate]\label{cor:local}
At a generic regular point, one can choose a primitive $g'=a$ and a branch of its local inverse so that
\[
 g(F(x,y))=g(x)+g(y),\qquad
 F(x,y)=g^{-1}(g(x)+g(y)).
\]
No idempotent is required.
\end{corollary}

\begin{proof}
Choose a generic point $(x_0,y_0)$ such that $a$ is holomorphic and nonzero at $x_0,y_0,F(x_0,y_0)$. We may take a simply connected planar domain containing these three points and no poles of $a$ and define a primitive $g$ there. By \eqref{eq:invariant}, both partial derivatives of $g(F)-g(x)-g(y)$ vanish in a sufficiently small neighborhood of $(x_0,y_0)$. The constant difference is removed by a shift $g\mapsto g+C$. The nonzero value $a(F(x_0,y_0))$ ensures the required local inverse branch.
\end{proof}

\section{General analytic description of associative functions}

\vspace{2ex}

{\it Diagonal normalization}
\vspace{2ex}

\begin{theorem}[Universality of addition]\label{new:universal}
Every weakly associative complete analytic function in the sense defined above admits a representation
\begin{equation}\label{new:one}
 h_3(F(x,y))=h_1(x)+h_2(y),
\end{equation}
where $h_1,h_2,h_3$ are regular germs of one nonconstant complete analytic function $h$. The representation continues along paths of regular germs of $F$ in the sense of Lemma~\ref{new:transport}.
\end{theorem}

\begin{proof}
\emph{Step 1. Relations between coordinates at different positions.} Choose a triple for $P$ in \eqref{new:four}; for $Q,R,S$ use the triples obtained by continuing it as in Lemma~\ref{new:transport}. Denote them respectively by $p_i,q_i,r_i,s_i$, $i=1,2,3$. Set $U=r_1\circ p_3^{-1}$, $V=s_2\circ q_3^{-1}$, $W=s_3\circ r_3^{-1}$. Then \eqref{new:four} means
\[
 W\bigl(U(p_1(x)+p_2(y))+r_2(z)\bigr)
 =s_1(x)+V(q_1(y)+q_2(z)).
\]
The mixed derivative with respect to $x,z$ gives $W''=0$, and then the mixed derivatives with respect to $x,y$ and $y,z$ give $U''=V''=0$. Thus $U,V,W$ are affine. Comparing derivatives with respect to individual variables, we obtain affine equivalence of the pairs of germs
\begin{equation}\label{new:pairs}
 (p_1,s_1),\ (p_2,q_1),\ (r_2,q_2),\
 (p_3,r_1),\ (q_3,s_2),\ (r_3,s_3).
\end{equation}
Each pair consists of germs at the same point of the one-dimensional plane (respectively $x,y,z,P,Q$ and the common output). By Lemma~\ref{new:transport}, $p_1,q_1,r_1,s_1$ belong to one complete analytic function $g$. Since $p_2$ is affinely related to $q_1$ and $p_3$ to $r_1$, the original identity for $P$ can be rewritten as
\begin{equation}\label{new:affine}
 g_3(P(x,y))=A g_1(x)+B g_2(y)+C,\quad AB\ne0,
\end{equation}
where $g_i$ are now germs of one function $g$ (the coefficients $A,B,C$ are constant). Continuation along the previous paths gives representations for $Q,R,S$ with the same $A,B,C$ and the corresponding continuations of $g_i$. The affine relations \eqref{new:pairs} are preserved.

\emph{Step 2. Affine monodromy.} For a fixed germ $g_*$, denote by $\mathcal M$ the set of affine transformations $T(t)=at+b$, $a\ne0$, for which $T\circ g_*$ is obtained by continuing $g_*$ along a closed path. This is a group: continuation commutes with a constant affine transformation, and the reverse path realizes the inverse transformation. If two germs of $g$ at the same point are affinely related, the corresponding affine transformation belongs to $\mathcal M$. To see this, go from $g_*$ to the first germ, continue to the second, and return along the reverse of the first path, continuing the affine identity. This also shows that any $T\in\mathcal M$ is realized at any germ of $g$ by the conjugate path. These assertions do not require a common domain on which all branches are simultaneously regular.

Let $\mathcal L\subset\CC^*$ be the group of linear multipliers of transformations in $\mathcal M$. Compare the four identities of the form \eqref{new:affine} in the associativity identity. Introduce coordinates $X,Y,Z$ on the external arguments, taking respectively the first and second coordinates of $P$ and the second coordinate of $Q$. Transitions between germs at the six common points listed in \eqref{new:pairs} are affine transformations $T_x,T_y,T_z,T_u,T_v,T_w\in\mathcal M$. Orienting each from the selected germ to the required one, we obtain
\begin{multline*}
 T_w\bigl(A T_u(AX+BY+C)+BT_z(Z)+C\bigr)\\
 =AT_x(X)+BT_v(AT_y(Y)+BZ+C)+C.
\end{multline*}
If $T_j(t)=a_jt+b_j$, comparison of the coefficients of $X,Z$ gives $A=a_x/(a_wa_u)$, $B=a_wa_z/a_v$. Hence $A,B\in\mathcal L$. Choose elements $T_A(t)=At+a$ and $T_B(t)=Bt+b$ of the group $\mathcal M$. Replacing the input germs $g_1,g_2$ in \eqref{new:affine} by their continuations $T_A\circ g_1,T_B\circ g_2$ yields $g_3(P)=\widehat g_1(x)+\widehat g_2(y)+C_0$, where $C_0=C-a-b$. With $h=g+C_0$ this becomes \eqref{new:one}. All three germs belong to one complete function $h$; further continuation is possible by Lemma~\ref{new:transport}. Local invertibility of the output germ gives the required singular conjugation.
\end{proof}

\begin{remark}
The theorem asserts reduction to addition in the sense of the existence of compatible germs and their simultaneous continuations. It does not assert that every arbitrarily selected component of $h^{-1}(h(x)+h(y))$ automatically satisfies associativity for independent branch choices. The reverse construction is associative when both triple compositions are evaluated in the same additive parameter. Equality of all branches or a global group action requires different, stronger definitions.
\end{remark}

\begin{corollary}[Invariant form in the multivalued case]
In the notation of Theorem~\ref{new:universal}, there exists a nonzero complete analytic function $a=h'$ whose germs satisfy
\[
 a_3(F)F_x=a_1(x),\qquad a_3(F)F_y=a_2(y).
\]
Here all $a_i$ are germs of the same function, and the identities continue simultaneously with the additive coordinates. In particular, the form $a(t)\,dt$ is additive with respect to $F$ in the sense of compatible germs.
\end{corollary}
\begin{proof}
Differentiate \eqref{new:one} and apply Lemma~\ref{new:transport}. Single-valuedness of the form on the entire plane is not asserted in this setting.
\end{proof}
\vspace{2ex}
{\it Canonicity of the coordinate and geometry of singular conjugation}
\vspace{2ex}
\begin{proposition}[Uniqueness of the complete coordinate]\label{ext:unique}
If $h,\widetilde h$ realize representation \eqref{new:one} of the same complete function $F$, then $\widetilde h=ch+b$ as complete analytic functions, where $c\ne0$. In particular, the complete analytic form $\omega_F=h'(t)\,dt$ is unique up to a nonzero constant factor.
\end{proposition}
\begin{proof}
By Lemma~\ref{new:transport}, continue both triples to the same regular germ of $F$. Uniqueness of representation \eqref{new:three} gives $\widetilde h_i=ch_i+b_i$ with a common $c\ne0$ and $b_3=b_1+b_2$. In particular, equality of the first germs determines equality of the complete functions $\widetilde h=ch+b_1$. Differentiation gives the assertion about the complete forms. An arbitrary translation of the coordinate does not, in general, preserve normalization \eqref{new:one} for a fixed triple of germs.
\end{proof}

Let $S_h$ be the Riemann surface of holomorphic germs of the complete analytic function $h$, let $p:S_h\to\CC$ be projection to the argument, and let $H:S_h\to\CC$ be the value of the germ. Remove the points $H'=0$ (the derivative is taken in the local coordinate $p$). Denote the resulting surface by $S_h^*$. Consider the additive correspondence
\begin{equation}\label{ext:correspondence}
 {\cal A}_h=\{(P,Q,R)\in(S_h^*)^3:\ H(R)=H(P)+H(Q)\}.
\end{equation}

\begin{proposition}\label{ext:geometry}
Each nonempty connected component $C_0$ of correspondence ${\cal A}_h$ generates a complete analytic function. Its regular germs with both partial derivatives nonzero are obtained from $C_0$ by the projection
\[
 x=p(P),\qquad y=p(Q),\qquad F(x,y)=p(R).
\]
Every weakly associative complete function is generated by such a component for its additive coordinate.
\end{proposition}
\begin{proof}
Since $dH(R)\ne0$, the correspondence is a smooth two-dimensional complex manifold; the projection $(P,Q,R)\mapsto(p(P),p(Q))$ is locally biholomorphic. Thus each point defines a regular germ of $F$ with $F_xF_y\ne0$; these germs continue analytically along paths in $C_0$. Conversely, continue one generated germ along a path of germs of $F$ with $F_xF_y\ne0$. The differential criterion for complexity one persists under continuation, so the proof of Lemma~\ref{new:transport} applies. It simultaneously continues the three germs of $h$ along the projections $x,y,F$, preserving membership in $S_h^*$ and equality \eqref{new:one}. Hence the path lifts to the same component. The regular part of the domain of germs of $F$ with $F_xF_y\ne0$ is connected: removing a proper complex analytic subset of a connected Riemann domain does not disconnect it. Finally, Theorem~\ref{new:universal} gives an initial point of the correspondence for every weakly associative $F$.
\end{proof}

This description does not claim a one-to-one correspondence between components and complete functions: different components may generate the same complete function. Nor does existence of a component imply associativity.

\vspace{2ex}
{\it Affine monodromy and the compatibility condition}
\vspace{2ex}
\begin{lemma}\label{ext:monodromy}
For a nonconstant complete function $h$, the set
\[ M_h=\{T(t)=at+b:\ a\ne0,\ T\circ h=h\ \text{as complete functions}\} \]
is a group. Equivalently, for one (and hence every) germ $h_*$, the function $T\circ h_*$ is a continuation of $h_*$ along a closed path in the argument plane. Two germs of $h$ at the same argument related by an affine transformation $T$ determine $T\in M_h$.
\end{lemma}
\begin{proof}
An affine change of values commutes with analytic continuation. Two complete functions are equal if and only if they have a common germ. This proves all assertions, including closure under composition and inversion.
\end{proof}

The group $ M_h$ describes only affine transitions between branches; arbitrary pairs of germs of $h$ at the same argument need not be affinely related. Under $h\mapsto Ah+B$, $A\ne0$, the group changes by conjugation in the affine group. Thus its conjugacy class is an invariant of the complete weakly associative function by Proposition~\ref{ext:unique}.

\begin{proposition}[Criterion for four germs]\label{ext:matching}
Choose four germs $P,Q,R,S$ of a complete function generated by a component of \eqref{ext:correspondence}. Suppose both compositions $R(P(x,y),z)$ and $S(x,Q(y,z))$ are well-defined at a generic regular point $(x_0,y_0,z_0)$ and agree there. Equip all four germs with additive triples consisting of germs of the same complete coordinate $h$ defining \eqref{ext:correspondence}. Independent affine normalizations that do not preserve membership in this complete function are not allowed here. Compare the corresponding coordinate germs at the six positions $x,y,z,P,Q$ and the common output. The associativity identity holds if and only if all six transitions are affine and, with the orientations specified below, their coefficients satisfy
\begin{equation}\label{ext:matching-eq}
\begin{gathered}
 a_wa_u=a_x,\qquad a_wa_u=a_va_y,\qquad a_wa_z=a_v,\\
 a_w(b_u+b_z)+b_w=b_x+a_vb_y+b_v.
\end{gathered}
\end{equation}
Here $T_j(t)=a_jt+b_j\in M_h$, $j=x,y,z,u,v,w$.
\end{proposition}
\begin{proof}
Denote the coordinate triples by $p_i,q_i,r_i,s_i$ as in the proof of Theorem~\ref{new:universal}. Set $X=p_1(x)$, $Y=p_2(y)$, $Z=q_2(z)$; orient the transitions as follows:
\[
\begin{array}{lll}
 s_1=T_x\circ p_1,&q_1=T_y\circ p_2,&r_2=T_z\circ q_2,\\
 r_1=T_u\circ p_3,&s_2=T_v\circ q_3,&s_3=T_w\circ r_3.
\end{array}
\]
If associativity holds, mixed derivatives as in Step 1 of the proof of Theorem~\ref{new:universal} imply that all transitions are affine. By Lemma~\ref{ext:monodromy} they belong to ${\cal M}_h$. In additive parameters the identity becomes
\[
 T_w\bigl(T_u(X+Y)+T_z(Z)\bigr)
 =T_x(X)+T_v\bigl(T_y(Y)+Z\bigr).
\]
The variables $X,Y,Z$ are independent, so comparing coefficients is equivalent to \eqref{ext:matching-eq}. Conversely, under these equalities both outputs have the same $s_3$-coordinate. They lie near the same initial point, where $s_3$ is locally invertible; hence they agree as germs. The common output value at the chosen point is essential: it permits comparison of two germs at the same point rather than different preimages of one value of $H$.
\end{proof}

Thus weak associativity is equivalent to existence of an appropriate regular diagram of four germs satisfying \eqref{ext:matching-eq}. This is a criterion for the existence of compatible compositions, not a claim of associativity for all independent branch choices.

\begin{proposition}[Counterexample to the unconditional converse]\label{ext:counter}
There exists a univalent holomorphic function $h$ on a disc with nonempty additive correspondence, but none of the complete functions generated by it is weakly associative.
\end{proposition}
\begin{proof}
On $\mathbb D=\{t:|t|<1\}$ set
\[
 h(t)=2+\frac45t+\frac1{20}\sum_{j=1}^{\infty}
                   \frac{t^{2^j}}{2^{2j}}.
\]
We have $|h'-4/5|\le1/20$, so $\operatorname{Re}h'>0$. Integration along the segment joining two points of the disc proves univalence. The unit circle is a natural boundary: for each root of unity $\xi$ of order $2^k$, the real part of $\xi^2 h''(r\xi)$ as $r\to1-0$ tends to $+\infty$. Indeed, all terms with $j\ge k$ (and $j\ge1$) are positive and tend to $(1-2^{-j})/20$, and there are only finitely many remaining terms. Such $\xi$ are dense on the circle, so no arc can be crossed by analytic continuation. Thus the surface of regular germs of $h$ is exactly $\mathbb D$. Moreover,
\[
 \frac{71}{60}<\operatorname{Re}h(t)<\frac{169}{60}.
\]
Two values can sometimes be added within $h(\mathbb D)$: for example, $2h(-9/10)$ lies between $2$ and $h(1-0)=169/60$, and this real interval lies in $h(\mathbb D)$. But the sum of three values always has real part greater than $213/60>169/60$. Thus a triple composition in the additive parameter is impossible. By Proposition~\ref{ext:geometry}, every regular germ with nonzero partial derivatives of the generated complete function has all three arguments $x,y,F(x,y)$ in $\mathbb D$ and is described by the same single-valued $h$. Consequently, no triple composition of four such germs is possible at a generic regular point. If a weak associativity identity existed, we could choose a point at which all the partial derivatives involved were nonzero. This is a contradiction.
\end{proof}

This example shows that a natural boundary alone can obstruct the converse, even without multivaluedness of the coordinate. Singular conjugation in our sense must be distinguished from a global group action by invertible transformations.

\vspace{2ex}

{\it An ordinary idempotent: regular normalization}

\vspace{2ex}

\begin{lemma}\label{distlocal-associative-normal}
Let $H$ be a germ of a holomorphic associative function, possibly outside the principal class, with $H(0,0)=0$. Then $H$ is identically $0$, $x$, or $y$, or is reduced by the change $h^{-1}(H(h(x),h(y)))$, where $h(0)=0$, $h'(0)\ne0$, to $x+y$ or $xy$. These five cases are pairwise inequivalent in this sense.
\end{lemma}

\begin{proof}
Set $r(x)=H(x,0)$ and $s(y)=H(0,y)$. Substituting zero arguments into associativity gives $r\circ r=r$ and $s\circ s=s$. A nonconstant holomorphic germ $r$ is an open mapping, so $r(r(x))=r(x)$ implies $r(t)=t$; a constant $r$ is zero. The same holds for $s$.

If $r=x$, $s=0$, associativity with zero as the middle argument gives
\[
 H(x,y)=H(H(x,0),y)=H(x,H(0,y))=H(x,0)=x.
\]
The case $r=0$, $s=y$ similarly gives $H=y$.

Suppose $r=x$, $s=y$. Put $v(t)=H_y(t,0)$; then $v(0)=1$. Differentiating associativity with respect to the last argument at zero gives
\[
 v(H(x,y))=H_y(x,y)v(y).
\]
Choose a holomorphic function $b$ with $b(0)=0$ and $b'=1/v$. Then
\[
 \frac{\partial}{\partial y}b(H(x,y))=b'(y).
\]
Integrating with respect to $y$ and substituting $y=0$ gives $b(H(x,y))=b(x)+b(y)$. Since $b'(0)=1$, the coordinate $b$ reduces $H$ to addition.

It remains to consider $r=s=0$. If $H\equiv0$, the assertion holds. Otherwise write
\[
 H(x,y)=\sum_{j\ge n}b_j(x)y^j,
 \qquad n\ge1,\qquad b_n\not\equiv0.
\]
On the left of $H(H(x,y),z)=H(x,H(y,z))$, the coefficient of $z^n$ is $b_n(H(x,y))\not\equiv0$. The latter follows from nonconstancy of $H$ and openness of its image. If $n>1$, the right side has order in $z$ at least $n^2$, which is impossible. Hence $n=1$, and the function
\[
 b(x)=H_y(x,0)\not\equiv0
\]
satisfies
\begin{equation}\label{distlocal-character}
 b(H(x,y))=b(x)b(y).
\end{equation}
Since $r=s=0$, there exist holomorphic functions $K,u$ and an integer $m\ge1$ such that
\[
 H(x,y)=xyK(x,y),\qquad b(t)=t^m u(t),\qquad u(0)\ne0.
\]
Substitution into~\eqref{distlocal-character} and cancellation of $x^my^m$ give
\[
 K(x,y)^m u(H(x,y))=u(x)u(y).
\]
At $x=y=0$ this yields $K(0,0)\ne0$. But $b(x)=xK(x,0)$, so $m=1$ and $b'(0)=K(0,0)\ne0$. Thus $b$ is a local coordinate, and~\eqref{distlocal-character} reduces $H$ to multiplication.

The functions $0,x,y$ are invariant under every admissible coordinate change. Addition and multiplication depend essentially on both variables, and their orders at the origin are one and two, respectively. Order is preserved by such changes. This proves pairwise inequivalence of all five cases.
\end{proof}

In the multiplicative normal form, reduction to addition requires a logarithmic coordinate away from zero; in the additive form the coordinate is regular at the idempotent.

\section{Globally meromorphic associative functions}

Rational associative functions were classified in \cite{Cheritat,BGM}. In this section, the passage from meromorphicity to rationality and the classification are obtained directly from the invariant form, without invoking a classification theorem. Neither commutativity nor existence of an identity or finite idempotent is assumed.

\begin{theorem}[Meromorphic rigidity]\label{thm:main}
Suppose $F\in\mathcal{M}(\CC^2)$ is weakly associative. Then $F\in\CC(x,y)$. More precisely, there exists a M\"obius transformation
\[
 M(t)=\frac{\alpha t+\beta}{\gamma t+\delta},
 \qquad \alpha\delta-\beta\gamma\ne0,
\]
for which one of the following two identities of rational functions holds:
\begin{align}
 F(x,y)&=M^{-1}\bigl(M(x)+M(y)\bigr),\label{eq:addnormal}\\
 F(x,y)&=M^{-1}\bigl(M(x)M(y)\bigr).\label{eq:multnormal}
\end{align}
In particular, $F$ is commutative. If $F$ is entire on $\CC^2$, then either 
\begin{align} F(x,y)&=x+y+\beta,\qquad \beta\in\CC,\label{eq:entireadd}\\ \text{or}\quad F(x,y)&=c+\lambda(x-c)(y-c),\qquad c\in\CC,\quad\lambda\in\CC^*.\label{eq:entiremult} \end{align}
\end{theorem}

The proof has three parts. First we construct the invariant form. Then, if $F$ has a polar divisor, rationality of the form allows us to classify translations. Finally, for entire $F$ we separately treat the cases in which the coefficient of the form is entire or has a pole. The proof does not assume commutativity, an identity, or an ordinary idempotent.
\vspace{2ex}
{\it A pole of the law makes the invariant form rational}
\vspace{2ex}
\begin{lemma}\label{lem:pole}
If $F$ has a nonempty polar divisor, then $a\in\CC(t)$.
\end{lemma}

\begin{proof}
By \eqref{eq:invariant}, throughout $H$ we have
\begin{equation}\label{eq:compositionquotient}
 a(F(x,y))=\frac{a(x)}{F_x(x,y)}.
\end{equation}
The right side is a meromorphic function on $\CC^2$. Choose a generic smooth point of an irreducible component of the polar divisor of $F$ and a generic analytic curve transverse to that component. Denote the curve parameter by $s$, with $s=0$ at the chosen point. The curve can be chosen so that the restriction of the right side of \eqref{eq:compositionquotient} is defined as a meromorphic germ $R(s)$.

On this curve $F(s)=s^{-m}u(s)$, where $m\ge1$ and $u(0)\ne0$. Choosing a local branch of $u^{-1/m}$ and changing the parameter, we may assume $F(s)=s^{-m}$. Then
\[
 a(s^{-m})=R(s),
\]
where $R$ is meromorphic at $s=0$. Write its convergent Laurent series
\[
 R(s)=\sum_{j\ge-N}c_js^j.
\]
The left side is invariant under $s\mapsto\zeta s$ for $\zeta^m=1$. Hence $c_j=0$ unless $m$ divides $j$. Thus the substitution $v=s^m$ turns the series into a meromorphic germ
\[
 a(1/v)=\sum_k c_{mk}v^k
\]
with finitely many negative powers. Therefore $a$ extends meromorphically across infinity. A meromorphic function on $\PP^1$ is rational.
\end{proof}
\vspace{2ex}
{\it A rational form and M\"obius translations}

\vspace{2ex}

\begin{lemma}\label{lem:mobius}
Let $\omega$ be a nonzero rational meromorphic $1$-form on $\PP^1$, and let $f:\CC\to\PP^1$ be a nonconstant meromorphic map. If $f^*\omega=\omega$ as an identity of meromorphic forms on $\CC$, then $f$ is M\"obius.
\end{lemma}

\begin{proof}
Let $D=\supp\operatorname{div}\omega$. For $t_0\in\CC$ with $f(t_0)=p$ and local degree $e\ge1$ we have
\begin{equation}\label{eq:orders}
 \ord_{t_0}(f^*\omega)
 =e(\ord_p\omega+1)-1.
\end{equation}
If $p\in D$, the right side is nonzero and has the same sign as $\ord_p\omega$. Consequently,
\begin{equation}\label{eq:divisorpreimage}
 f^{-1}(D)\subset D\cap\CC.
\end{equation}

First suppose $|D|\ge3$. If $f$ were transcendental, the great Picard theorem would preclude finite fibers over three distinct values of the sphere. This contradicts \eqref{eq:divisorpreimage}. Hence $f$ is rational. The equality of forms extends to $\PP^1$ and gives $f^{-1}(D)\subset D$ including infinity. For $d=\deg f$ the ramification contribution over $D$ is
\[
 \sum_{t\in f^{-1}(D)}(e_t-1)
 =d|D|-\#f^{-1}(D)\ge(d-1)|D|.
\]
If $d>1$, the right side exceeds $2d-2$, contradicting the Riemann--Hurwitz formula. Thus $d=1$.

It remains to consider $|D|\le2$. The support cannot be empty since the divisor of a nonzero meromorphic $1$-form on the sphere has degree $-2$. If $D$ consists of one point, send it to infinity by a M\"obius coordinate $w=M(t)$. Then $\omega=c\,dw$, $c\ne0$, and invariance implies
\[
 M(f(t))=M(t)+C.
\]
Thus $f$ is M\"obius.

Suppose $D=\{p,q\}$. Choose $M(p)=0$, $M(q)=\infty$. Then $\omega=cw^k\,dw$ for an integer $k$. Denote $h=M\circ f$ and $w=M(t)$. Invariance becomes
\[
 h^k\,dh=w^k\,dw.
\]
For $k=-1$ we obtain $h=Cw$ with $C\ne0$. For $k\ne-1$ set $n=k+1$. Integration gives an identity of meromorphic functions on $\CC$
\begin{equation}\label{eq:powers}
 h^n=w^n+C.
\end{equation}
For $|n|=1$ this immediately implies that $h$ is M\"obius in $w$. Suppose $|n|\ge2$. If $C\ne0$, the right side has $|n|$ simple zeros on the sphere; at most one corresponds to $t=\infty$. Thus there is a simple zero at a finite $t$. This is impossible because the order of every zero or pole of $h^n$ is divisible by $n$. The argument also applies when $n<0$. Hence $C=0$ and $h=\zeta w$, where $\zeta^n=1$. Again $f$ is M\"obius.
\end{proof}

\vspace{3ex}

\begin{theorem}\label{thm:polarcase}
If $F$ satisfies the hypotheses of Theorem~\ref{thm:main} and has a nonempty polar divisor, then $F$ has one of the forms \eqref{eq:addnormal}, \eqref{eq:multnormal}.
\end{theorem}

\begin{proof}
By Lemma~\ref{lem:pole}, the form $\omega=a(t)\,dt$ is rational. For generic fixed $x$, the translation $L_x(t)=F(x,t)$ is a nonconstant meromorphic function on $\CC$, and the second identity of \eqref{eq:invariant} gives $L_x^*\omega=\omega$. This equality is initially known on an open domain and extends to all of $\CC$: since $\omega$ is rational, both sides are globally meromorphic. By Lemma~\ref{lem:mobius}, $L_x$ is M\"obius. The same holds for generic right translations.

Essential dependence on $x$ means that $L_x$ form a nonconstant local holomorphic family of M\"obius transformations. To see this rigorously, choose three generic points $t_1,t_2,t_3$: near a generic $x_0$, the values $F(x,t_j)$ are holomorphic and pairwise distinct and hence determine a unique M\"obius transformation holomorphically. For generic parameters it agrees with $L_x$, and equality then extends by the identity theorem.

Each $L_x$ preserves the divisor of $\omega$. If its support $D$ contains at least three points, the group of M\"obius transformations preserving $D$ is finite: it permutes the finite set $D$, and a transformation fixing three points is the identity. A nonconstant holomorphic family in a finite group is impossible.

If $|D|=2$, write $\omega=cw^k\,dw$ as in the preceding lemma. The orders of the form at $0$ and $\infty$ are $k$ and $-k-2$. For $k\ne-1$ these are distinct, so a M\"obius transformation preserving the form fixes both points individually and has the form $w\mapsto\alpha w$. Preservation of the form gives $\alpha^{k+1}=1$, again only finitely many possibilities. Thus for a two-point support we must have $k=-1$.

Exactly two types of forms remain:
\begin{equation}\label{eq:twoforms} \omega=c\,dM \quad\text{or}\quad \omega=c\,\frac{dM}{M},\qquad c\ne0, \end{equation}
where $M$ is M\"obius. In the first case, the two identities \eqref{eq:invariant} mean that both partial derivatives of $M(F)-M(x)-M(y)$ vanish. Therefore
\[
 M(F)=M(x)+M(y)+C.
\]
The change $N=M+C$ gives $N(F)=N(x)+N(y)$.

In the second case, on a generic regular domain both logarithmic derivatives of the ratio $M(F)/(M(x)M(y))$ vanish. Therefore
\[
 M(F)=\lambda M(x)M(y),\qquad \lambda\ne0.
\]
With $N=\lambda M$ we obtain $N(F)=N(x)N(y)$. These identities, obtained locally, extend meromorphically to $\CC^2$ since $M$ is rational. They give \eqref{eq:addnormal}, \eqref{eq:multnormal} and at the same time rationality of $F$.
\end{proof}

\begin{remark}
If only rationality is needed, once generic left and right translations are known to be M\"obius it suffices to reconstruct $F$ from three slices. Let $y_1,y_2,y_3$ be distinct generic points and let $f_j(x)=F(x,y_j)$ be rational functions. Then
\[
 \frac{(F(x,y)-f_1(x))(f_2(x)-f_3(x))}
 {(F(x,y)-f_3(x))(f_2(x)-f_1(x))}
 =\frac{(y-y_1)(y_2-y_3)}{(y-y_3)(y_2-y_1)}.
\]
Solving this equality for $F$ gives a rational function of $x,y$. The preceding proof also yields the full classification without an external classification theorem.
\end{remark}

{\it An entire law with entire coefficient of the form.}
Now $F$ is entire on $\CC^2$. In this case $H=\CC^2$, the composition $a\circ F$ is globally meromorphic, and both triple compositions in \eqref{eq:assoc} are entire on $\CC^3$. Thus weak associativity becomes a global identity.

\begin{lemma}\label{lem:iterate}
If an entire function $f:\CC\to\CC$ has a second iterate $f\circ f$ without fixed points, then $f(t)=t+\beta$, where $\beta\ne0$.
\end{lemma}

\begin{proof}
The function $f$ itself has no fixed points and is therefore nonconstant. The function
\[
 H(t)=\frac{f(f(t))-t}{f(t)-t}
\]
is entire. It omits $0$ by hypothesis. It also omits $1$, since otherwise $f(f(t))=f(t)$, so $f(t)$ would be a fixed point of $f$. By the little Picard theorem $H=\lambda\in\CC\setminus\{0,1\}$. Differentiation yields
\[
 f'(t)\bigl(f'(f(t))-\lambda\bigr)=1-\lambda\ne0.
\]
Thus $f'$ never vanishes and $f'\circ f$ omits $\lambda$. Since $f'$ never vanishes, the composition $f'\circ f$ also omits $0$. By Picard it is constant. The open mapping property of the nonconstant $f$ and the identity theorem imply constancy of $f'$. Hence $f(t)=\alpha t+\beta$. Absence of fixed points is possible only for $\alpha=1$ and $\beta\ne0$.
\end{proof}

\begin{theorem}\label{thm:entireadd}
If $F$ is entire and the coefficient $a$ in \eqref{eq:invariant} has no finite poles, then $F(x,y)=x+y+\beta$ for some $\beta\in\CC$.
\end{theorem}

\begin{proof}
The function $a$ is entire and has an entire primitive $g$. After an additive normalization of $g$, from \eqref{eq:invariant} we obtain on all of $\CC^2$
\begin{equation}\label{eq:entireprimitive}
 g(F(x,y))=g(x)+g(y).
\end{equation}
If $g(x)\ne0$, then for $L_x(t)=F(x,t)$ we have
\[
 g(L_x(t))=g(t)+g(x),\qquad
 g(L_x^2(t))=g(t)+2g(x).
\]
Therefore $L_x^2$ has no fixed points. By Lemma~\ref{lem:iterate}, $L_x(t)=t+b(x)$. Put $b(x)=F(x,0)$; this is entire. The equality $F(x,y)=y+b(x)$ obtained on an open set extends to all of $\CC^2$.

Associativity is equivalent to
\[
 b(y+b(x))=b(y)+b(x).
\]
Differentiating with respect to $x$ gives
\[
 b'(y+b(x))b'(x)=b'(x).
\]
Essential dependence of $F$ on $x$ means that $b$ is nonconstant. Choose $x_0$ with $b'(x_0)\ne0$. Then $b'(y+b(x_0))=1$ for every $y$, i.e., $b'\equiv1$. Hence $b(x)=x+\beta$.
\end{proof}
\vspace{2ex}
{\it An entire law with a pole of the coefficient of the form}
\vspace{2ex}
\begin{theorem}\label{thm:entiremult}
If $F$ is entire and the coefficient $a$ in \eqref{eq:invariant} has at least one finite pole, then
\[
 F(x,y)=c+\lambda(x-c)(y-c),
 \qquad c\in\CC,\quad\lambda\in\CC^*.
\]
\end{theorem}

\begin{proof}
\textbf{Step 1. A two-sided absorbing element.} Let $p$ be a finite pole of $a$. For generic $x$, the function $L_x(y)=F(x,y)$ is nonconstant. For instance, choose $y_0$ for which $x\mapsto F_y(x,y_0)$ is not identically zero and exclude its discrete zero set. For the remaining $x$, the identity
\[
 a(L_x(y))L_x'(y)=a(y)
\]
shows that $F(x,p)$ is a pole of $a$: otherwise the left side would be holomorphic at $y=p$. On an open set the entire function $x\mapsto F(x,p)$ takes values in the discrete set of poles of $a$. It is therefore constant, and the identity theorem gives
\[
 F(x,p)\equiv c.
\]
Associativity gives
\[
 F(x,c)=F(x,F(y,p))=F(F(x,y),p)=c.
\]
Let $r(y)=F(c,y)$. Then
\[
 F(x,r(y))=F(x,F(c,y))=F(F(x,c),y)=r(y).
\]
If $r$ were nonconstant, its image would contain an open set on which $F(x,t)=t$ for every $x$. By the identity theorem, $F$ would be independent of $x$, which is impossible. Thus $r$ is constant, and $r(c)=c$ gives
\begin{equation}\label{eq:absorbing}
 F(x,c)=F(c,y)=c.
\end{equation}

\medskip
\noindent\textbf{Step 2. A multiplicative character.}
Expand
\[
 F(x,c+z)=c+\sum_{j\ge1}b_j(x)z^j.
\]
The coefficients $b_j$ are entire. There is a least $n\ge1$ such that $b_n\not\equiv0$. In the identity
\[
 F(F(x,y),c+z)=F(x,F(y,c+z))
\]
the coefficient of $z^n$ on the left is $b_n(F(x,y))$, whereas on the right, if $n>1$, the first possible terms have order at least $n^2$. But $b_n(F)\not\equiv0$ because $F$ is nonconstant and open. Hence $n=1$. Set
\[
 b(x)=F_y(x,c)\not\equiv0.
\]
Comparing the coefficients of $z$ gives
\begin{equation}\label{eq:character}
 b(F(x,y))=b(x)b(y).
\end{equation}

\medskip
\noindent\textbf{Step 3. A simple zero of the character.}
From \eqref{eq:absorbing} we obtain $b(c)=0$ and the local factorization
\[
 F(x,y)-c=(x-c)(y-c)K(x,y)
\]
with holomorphic $K$. Write $b(t)=(t-c)^m u(t)$, where $m\ge1$ and $u(c)\ne0$. Substitution into \eqref{eq:character} and cancellation of $(x-c)^m(y-c)^m$ give the holomorphic identity
\[
 K(x,y)^m u(F(x,y))=u(x)u(y).
\]
At $x=y=c$ we obtain
\[
 K(c,c)^m u(c)=u(c)^2.
\]
Hence $K(c,c)\ne0$. But $b(x)=(x-c)K(x,c)$, so
\begin{equation}\label{eq:simplezero}
 b'(c)=K(c,c)\ne0.
\end{equation}

\medskip
\noindent\textbf{Step 4. Surjectivity of the character.}
Let $S=b(\CC)$. By \eqref{eq:simplezero}, the set $S$ contains a disc $\{|z|<\varepsilon\}$ about zero. It is unbounded by Liouville's theorem, since $b$ is nonconstant and entire. Finally, \eqref{eq:character} implies that $S$ is closed under multiplication. For any $w\in\CC$ choose nonzero $u\in S$ with modulus large enough that $|w/u|<\varepsilon$. Then $u,w/u\in S$, so $w\in S$. Thus
\begin{equation}\label{eq:surjective}
 b(\CC)=\CC.
\end{equation}

\medskip
\noindent\textbf{Step 5. An identity and invertible translations.}
Choose $e$ with $b(e)=1$. By \eqref{eq:character}, $b(F(e,y))=b(y)$. For $y$ near $c$, both $y$ and $F(e,y)$ lie near $c$ because $F(e,c)=c$. Local injectivity of $b$ by \eqref{eq:simplezero} gives $F(e,y)=y$ near $c$ and then on all of $\CC$ by the identity theorem. Similarly, using $F(c,e)=c$, we obtain $F(y,e)=y$. Thus $e$ is a two-sided identity.

The same argument shows that every point of the fiber $b^{-1}(1)$ would be a two-sided identity. Uniqueness of the identity gives
\begin{equation}\label{eq:onefiber}
 b^{-1}(1)=\{e\}.
\end{equation}
For $x$ with $b(x)\ne0$, by \eqref{eq:surjective} there exists $y$ such that $b(y)=1/b(x)$. From \eqref{eq:character} and \eqref{eq:onefiber} we obtain $F(x,y)=F(y,x)=e$. Associativity means that
\[
 L_x\circ L_y=L_y\circ L_x=\id_{\CC}.
\]
Therefore $L_x$ is an entire automorphism of the plane, hence affine. From $L_x(c)=c$ and $L_x'(c)=b(x)$ we obtain
\[
 F(x,t)=c+b(x)(t-c).
\]
By the identity theorem, this equality extends to the zeros of $b$ as well. Substituting $t=e$ gives
\[
 x=c+b(x)(e-c).
\]
Since $b(c)=0$ and $b(e)=1$, we have $e\ne c$. Hence $b(x)=(x-c)/(e-c)$, and the required formula follows with $\lambda=(e-c)^{-1}$.
\end{proof}

\begin{proof}[Proof of Theorem~\ref{thm:main}]
If the polar divisor of $F$ is nonempty, Theorem~\ref{thm:polarcase} applies. If it is empty, the meromorphic function $F$ is holomorphic on $\CC^2$: possible singularities of codimension at least two are removable. In this case the coefficient $a\in\mathcal{M}(\CC)$ is either entire or has a finite pole. Theorems \ref{thm:entireadd} and \ref{thm:entiremult} yield \eqref{eq:entireadd} and \eqref{eq:entiremult}, respectively. The first is conjugate to addition via $M(t)=t+\beta$, the second to multiplication via $M(t)=\lambda(t-c)$. All these laws are rational and commutative. Conversely, M\"obius conjugates of addition and multiplication satisfy associativity on a common domain of well-defined compositions, and hence as a rational identity.
\end{proof}
\vspace{2ex}
{\it Idempotents and the form of the invariant differential}
\vspace{2ex}

A \emph{finite ordinary idempotent} is a point $p\in\CC$ such that $F$ is holomorphic near $(p,p)$ and $F(p,p)=p$. Nonzero partial derivatives are \emph{not} required. For a rational law on $\PP^1$ we likewise speak of an ordinary idempotent $p\in\PP^1$ if the rational map $\PP^1\times\PP^1\dashrightarrow\PP^1$ is regular at $(p,p)$ and takes the value $p$ there.

Multiplication $uv$ has three ordinary idempotents: $0,1,\infty$. Regularity at $(\infty,\infty)$ is seen in coordinates $s=1/u$, $t=1/v$, $w=1/(uv)$, where $w=st$. The indeterminacy points of multiplication are $(0,\infty)$ and $(\infty,0)$. Addition $u+v$ has exactly one ordinary idempotent, $0$: the point $(\infty,\infty)$ is an indeterminacy point. M\"obius conjugation preserves these properties.

\begin{corollary}\label{cor:noidempotent}
Under the hypotheses of Theorem~\ref{thm:main}, there are no finite ordinary idempotents if and only if for some $c\in\CC$
\begin{equation}\label{eq:noidempotent}
 F(x,y)=\frac{xy-c^2}{x+y-2c}.
\end{equation}
\end{corollary}

\begin{proof}
The multiplicative type has three distinct ordinary idempotents on the sphere. At most one can be infinite, so at least two are finite.

For the additive type, the unique ordinary idempotent is $M^{-1}(0)$. Absence of a finite ordinary idempotent is equivalent to $M(\infty)=0$, that is,
\[
 M(t)=\frac{\lambda}{t-c},\qquad \lambda\ne0.
\]
Substitution into \eqref{eq:addnormal} gives
\[
 F(x,y)=c+\frac{(x-c)(y-c)}{x+y-2c}
 =\frac{xy-c^2}{x+y-2c}.
\]
For $t\ne c$ we have $F(t,t)=(t+c)/2\ne t$. The law is not holomorphic at $(c,c)$, as explained below. Thus there is indeed no finite ordinary idempotent.
\end{proof}

\begin{remark}[Continuation along the diagonal]\label{rem:diagonal}
Absence of an ordinary idempotent does not imply absence of roots of the meromorphically continued diagonal equation. For \eqref{eq:noidempotent}, the diagonal restriction $F(t,t)=(t+c)/2$ extends to $t=c$ and takes the value $c$ there. However, the original function of two variables does not extend holomorphically to $(c,c)$. Indeed, with $x=c+u$, $y=c+v$,
\[
 F(x,y)-c=\frac{uv}{u+v}.
\]
Along $v=0$ the limit is $0$, whereas along $v=-u+u^2$ it is $-1$. Consequently, $(c,c)$ remains an indeterminacy point despite the extendibility of the diagonal restriction.
\end{remark}

\begin{remark}[Idempotents and nondegeneracy of derivatives]
If we additionally require $F_x(p,p)F_y(p,p)\ne0$, we obtain a different condition, for which Corollary~\ref{cor:noidempotent} is false. For example,
\[
 F(x,y)=\frac{xy}{x+y-1}
\]
is conjugate to multiplication via $M(t)=t/(t-1)$. Its finite ordinary idempotents are $0$ and $1$, but at both points $F_x(p,p)=F_y(p,p)=0$.
\end{remark}

\vspace{3ex}

\begin{corollary}\label{cor:forms}
Under the hypotheses of Theorem~\ref{thm:main}, the coefficient $a$ has, up to a nonzero constant factor, one of the forms
\begin{equation}\label{eq:coefficients}
 1,\qquad \frac{1}{t-c},\qquad \frac{1}{(t-c)^2},
 \qquad \frac{1}{(t-c)(t-d)}\quad(c\ne d).
\end{equation}
Equivalently, $1/a(t)$ is a nonzero polynomial of degree at most two. In particular, $a$ has no finite zeros and $a'/a$ is rational.
\end{corollary}

\begin{proof}
For the additive type take $a=M'$, which gives a constant or a function proportional to $(t-c)^{-2}$. For the multiplicative type take $a=M'/M$. If $M(t)=(\alpha t+\beta)/(\gamma t+\delta)$, then
\[
 \frac{M'(t)}{M(t)}
 =\frac{\alpha\delta-\beta\gamma}
 {(\alpha t+\beta)(\gamma t+\delta)}.
\]
This gives either one simple pole or two distinct simple poles. Completeness of the list follows from uniqueness of the invariant form up to a constant factor.
\end{proof}
\vspace{2ex}
{\it Singular conjugation of meromorphic laws.}
\vspace{2ex}
In the globally single-valued meromorphic case, Theorem~\ref{thm:main} gives $h=M$ or $h=\log M$. Poles and logarithmic singularities suffice. A logarithm is necessary for multiplication: differentiating $h(xy)=h(x)+h(y)$ with respect to $y$ at a generic point, for compatible germs, gives $h_i'(t)=c_i/t$ for the corresponding germs; in particular, the additive coordinate has nontrivial logarithmic monodromy. For a single-valued choice near the identity this is simply $th'(t)=h'(1)\ne0$. Thus no algebraic coordinate reduces multiplication to addition. At the group level, $(\CC^*,\cdot)$ is the quotient of $(\CC,+)$ by $2\pi i\mathbb Z$.

\section{Algebraic associative functions}

{\it Three types.}
The classification of algebraic laws follows from Theorem~\ref{new:universal} and the theory of functions of complexity one \cite{Beloshapka2016}. We recall the key argument in order to account explicitly for the absence of an idempotent and for different inverse germs.

\begin{theorem}\label{new:alg}
If $F$ is algebraic and satisfies the hypotheses of Theorem~\ref{new:universal}, its additive coordinate can be represented in one of three forms:
\begin{align*}
 &h(t)=A(t);\\
 &h(t)=c\log A(t),\quad c\ne0;\\
 &\wp_\Lambda(h(t))=A(t),
\end{align*}
where $A$ is a nonconstant algebraic function and $\Lambda$ is a rank-two lattice. All equalities concern compatible germs. In particular, $h'$ is algebraic. Under diagonal algebraic conjugation, the normal operations are respectively $x+y$, $xy$, and elliptic addition
\begin{equation}\label{new:ell}
 E_\Lambda(x,y)=-x-y+\frac{(\sqrt{P(x)}-\sqrt{P(y)})^2}{4(x-y)^2},
 \qquad P(t)=4t^3-g_2t-g_3,
\end{equation}
where $g_2^3-27g_3^2\ne0$.
\end{theorem}
\begin{proof}
Suppose $F$ satisfies an irreducible algebraic relation $Q(x,y,F)=0$. At a generic point $(x_0,y_0)$ set $u_0=h_1(x_0)$, $v_0=h_2(y_0)$. Introduce
\[
 f_1(u)=h_1^{-1}(u_0+u),\quad f_2(v)=h_2^{-1}(v_0+v),\quad
 f_3(w)=h_3^{-1}(u_0+v_0+w).
\]
Then $Q(f_1(u),f_2(v),f_3(u+v))=0$. The choice of a generic point ensures that the specializations $Q(X,f_2(0),Z)$ and $Q(f_1(0),Y,Z)$ have positive degree in $Z$. Substituting $v=0$ and $u=0$ shows algebraic dependence of $f_1$ and $f_3$, as well as of $f_2$ and $f_3$. Nonconstancy of all the functions and transitivity of algebraicity imply algebraic dependence of $f_3(u+v)$ on $f_3(u),f_3(v)$. This is essentially the normalization by slices in \cite[Theorem~1]{Beloshapka2016}. By the classical Weierstrass theorem, $f_3(w)$ is algebraic over either $w$, $e^{\alpha w}$ ($\alpha\ne0$), or $\wp_\Lambda(w)$. Inverting the dependence gives the first, second, or third form, respectively, for the germ $h_3$. Translation of the argument in the exponential is absorbed into a constant factor; in the elliptic case it is eliminated by the algebraic addition theorem for $\wp$. Since the three germs $h_i$ belong to one complete function, $A$ also continues as one algebraic function. In the elliptic case $h'=A'/\sqrt{P(A)}$; in the remaining cases algebraicity of $h'$ is immediate. Formula \eqref{new:ell} is the usual Weierstrass addition formula. For compatible branches we have $A(F)=A(x)+A(y)$, $A(F)=A(x)A(y)$, or $A(F)=E_\Lambda(A(x),A(y))$, respectively. This yields the diagonal algebraic conjugations.
\end{proof}

{\it A criterion for Abelian integrals.}
Let $a(t)$ be a nonzero algebraic function, $C$ the compact Riemann surface of the function field $\CC(t,a)$, and $\omega=a(t)\,dt$. Consider the additive coordinate $h=\int\omega$ (with an arbitrary integration constant) and the local laws defined through compatible inverse germs $h^{-1}(h(x)+h(y))$. Denote the period group by
\[
 \Pi_\omega=\left\{\int_\gamma\omega:\ 
 \gamma\in H_1(C\setminus\operatorname{Pol}(\omega),\mathbb Z)\right\}.
\]

\begin{theorem}[Periods and poles]\label{new:period}
Such a law is algebraic if and only if one of the following conditions holds:
\begin{enumerate}
\item $\Pi_\omega=0$; \item $\Pi_\omega=\lambda\mathbb Z$, $\lambda\ne0$, and all poles of $\omega$ are simple; \item $\Pi_\omega$ is a rank-two lattice in $\CC$, and $\omega$ is holomorphic on $C$.
\end{enumerate}
\end{theorem}
\begin{proof}
In the first case, the integral $A=\int\omega$ is single-valued and meromorphic on $C$ since all residues vanish. In the second case, $A=\exp((2\pi i/\lambda)\int\omega)$ is single-valued and near a simple pole, in local coordinate $s$, has the form $s^m e^{B(s)}$, $m\in\mathbb Z$, with holomorphic $B$. Thus $A$ is meromorphic on $C$. In the third case, integration modulo the period lattice gives a nonconstant holomorphic map $C\to\CC/\Pi_\omega$. Composition with $\wp_{\Pi_\omega}$ is meromorphic. In each case we obtain an algebraic function $A(t)$; integration constants can be absorbed by adding a constant, multiplying by a constant, or translating on the elliptic curve. The formulas of the preceding theorem show that the law is algebraic.

Conversely, algebraicity of the law and the argument with three inverse germs in Theorem~\ref{new:alg} give one of the three forms for the specified $h$ (this argument does not require a separate associativity assumption). On a finite algebraic covering $\pi:C'\to C$ we have, respectively,
\[
 \pi^*\omega=dA,\quad c\,dA/A,\quad dA/\sqrt{P(A)}.
\]
In the last case, if necessary, take a covering on which $\sqrt{P(A)}$ is single-valued. The period groups of these forms are, respectively, trivial, nonzero cyclic, or rank-two lattices. The last assertion uses a nonconstant map from a compact curve to an elliptic curve: after deleting finitely many branch values it is a finite covering, so the image of the fundamental group has finite index; restoring the deleted points does not change the image of periods.

For any such finite covering, the period group of the pullback has finite index in the original group: remove the poles and branch values, apply the finite-index property of the image of the fundamental group of a covering, then restore the deleted regular points. The Abelian period group is a subgroup of the additive group $\CC$; passing to a finite-index supergroup therefore preserves the trivial, cyclic, or lattice type. Finally, $\ord(\pi^*\omega)=e(\ord(\omega)+1)-1$ at local degree $e$; a pole cannot disappear, and a simple pole remains simple. Thus the restrictions on poles descend to $C$.
\end{proof}

For example, $h(t)=1/t+\log t$ has rational $h'$ and $h''/h'$, but $\omega=(1/t-1/t^2)\,dt$ has both a nonzero period and a double pole. Hence the corresponding analytic law is not algebraic. Rationality of the invariant coefficient alone is insufficient. The genus of $C$ need not be at most one: what matters is the existence of a map to one of the three one-dimensional algebraic groups with the specified differential.

\vspace{2ex}
{\it Elliptic classes}
\vspace{2ex}
\begin{proposition}\label{new:isog}
Allowing multivalued algebraic changes, two elliptic operations $E_{\Lambda_1},E_{\Lambda_2}$ are equivalent (in the sense of compatible regular germs) if and only if $c\Lambda_1$ and $\Lambda_2$ are commensurable for some $c\ne0$. Diagonal conjugation suffices; necessity holds even for three independent algebraic gauge transformations.
\end{proposition}
\begin{proof}
If the lattices are commensurable after the indicated scaling, the functions $\wp_{\Lambda_1}(u)$ and $\wp_{\Lambda_2}(cu)$ are meromorphic on a common compact torus and hence algebraically dependent. Thus $H=\wp_{\Lambda_2}\circ(c\,\wp_{\Lambda_1}^{-1})$ is an algebraic change conjugating the operations by the addition formula, for compatible branches.

Conversely, suppose there is an algebraic gauge transformation. In the additive parameters of the elliptic operations it defines three functions related by $H_3(u+v)=H_1(u)+H_2(v)$. Differentiation (or Proposition~3 of \cite{Beloshapka2016}) shows that all three are affine with a common multiplier $c\ne0$. Therefore one algebraic coordinate function has the form $\wp_{\Lambda_2}(c\,\wp_{\Lambda_1}^{-1}(t)+b)$. Under translations $u\mapsto u+\ell$, $\ell\in\Lambda_1$, it can have only finitely many germs over $\wp_{\Lambda_1}(u)$. The stabilizer under translations consists precisely of $\ell$ with $c\ell\in\Lambda_2$, since the full period group of $\wp_{\Lambda_2}$ is $\Lambda_2$. Thus $\Lambda_1\cap c^{-1}\Lambda_2$ has finite index in $\Lambda_1$ and, since both lattices have rank two, also in $c^{-1}\Lambda_2$.
\end{proof}

The additive and multiplicative types each give a single algebraic class; the elliptic type gives isogeny classes. Distinctness of the three types follows from uniqueness of the type of algebraic addition theorem and Proposition~3 of \cite{Beloshapka2016}: an algebraic gauge transformation changes the additive parameter only affinely and preserves algebraic dependence of the corresponding functions of that parameter. Allowing arbitrary singular analytic conjugations reduces all three types to addition in the sense of Theorem~\ref{new:universal}.

\section{Distributive pairs}

{\it Local distributive pairs}
\vspace{2ex}

In this section $F$ and $G$ are nonconstant holomorphic germs at $(0,0)\in\CC^2$ with $F(0,0)=G(0,0)=0$. Right and left distributivity take the form \eqref{distlocal-R}, \eqref{distlocal-L} and are understood as identities of holomorphic germs at $(0,0,0)$.

Pairs are considered equivalent under a simultaneous coordinate change
\begin{equation}\label{distlocal-equivalence}
 \begin{aligned}
 \widetilde F(x,y)&=h^{-1}(F(h(x),h(y))),\\
 \widetilde G(x,y)&=h^{-1}(G(h(x),h(y))),
 \qquad h(0)=0,\quad h'(0)\ne0.
 \end{aligned}
\end{equation}
Direct substitution shows that this change preserves associativity of each operation and both distributive laws. It also preserves essential dependence on each variable.

Recall that in the principal class
\begin{equation}\label{distlocal-essential}
 F_x\not\equiv0,\qquad F_y\not\equiv0,\qquad
 G_x\not\equiv0,\qquad G_y\not\equiv0.
\end{equation}
The remaining pairs, in which both operations are still nonconstant, constitute the \emph{degenerate class}.

\vspace{2ex}

{\it Classification of the principal class}

\vspace{2ex}

\begin{theorem}\label{distlocal-main}
Suppose the pair $(F,G)$ satisfies~\eqref{distlocal-essential}, both conditions~\eqref{distlocal-R},~\eqref{distlocal-L}, and at least one operation is associative. Then $G$ is associative, and after a simultaneous coordinate change the pair belongs to exactly one of the following two families:
\begin{align}
 \mathrm{(A)}\quad &G(x,y)=x+y,\qquad
 F(x,y)=x+\varphi(x-y),\label{distlocal-family-A}\\*
 &\varphi(0)=0,\qquad
 \varphi(t)\not\equiv0,\qquad \varphi(t)\not\equiv-t;
 \notag\\
 \mathrm{(B)}\quad &G(x,y)=xy,\qquad
 F(x,y)=\lambda x+\mu y,
 \quad \lambda\mu\ne0.
 \label{distlocal-family-B}
\end{align}
Here $\varphi$ is a holomorphic germ of one variable. Conversely, all the indicated pairs satisfy the hypotheses of the theorem. In the principal class, $F$ is associative if and only if the pair has form~\eqref{distlocal-family-B} with $\lambda=\mu=1$.
\end{theorem}

\begin{proof}
First suppose $G$ is associative. By Lemma~\ref{distlocal-associative-normal} and essential dependence on both variables, it can be reduced to $x+y$ or $xy$. Both normal forms are commutative, so conditions \eqref{distlocal-R} and~\eqref{distlocal-L} coincide for them.

If $G=x+y$, distributivity is equivalent to
\begin{equation}\label{distlocal-translation}
 F(x+z,y+z)=F(x,y)+z.
\end{equation}
Differentiating with respect to $z$ at $z=0$ gives $F_x+F_y=1$. In coordinates $u=x$, $v=x-y$, the general solution is $F=x+\varphi(x-y)$. Condition $F(0,0)=0$ gives $\varphi(0)=0$. All such functions satisfy~\eqref{distlocal-translation}. Moreover, $F_y\equiv0$ exactly when $\varphi\equiv0$, and $F_x\equiv0$ exactly when $\varphi(t)\equiv-t$. This gives family~\eqref{distlocal-family-A}.

If $G=xy$, distributivity becomes
\begin{equation}\label{distlocal-homogeneity}
 F(zx,zy)=zF(x,y).
\end{equation}
Substituting the convergent power series of $F$ and comparing powers of $z$, we see that only terms of total degree one can be nonzero. Hence $F=\lambda x+\mu y$, and essential dependence is equivalent to $\lambda\mu\ne0$. This is family \eqref{distlocal-family-B}; the converse is immediate.

Now assume only that $F$ is associative. Reduce it to addition or multiplication by the same lemma. For $F=x+y$, condition~\eqref{distlocal-R} becomes
\[
 G(x+y,z)=G(x,z)+G(y,z).
\]
Substituting $y=0$ and differentiating with respect to $y$ at $y=0$ give $G(0,z)=0$ and $G_x(x,z)=G_x(0,z)$. Thus $G(x,y)=xq(y)$ with holomorphic $q$. Condition~\eqref{distlocal-L} similarly gives $G(x,y)=yp(x)$. Consequently $G=kxy$ with a constant $k$, where $k\ne0$ by essential dependence. In particular, $G$ is associative. The change $h(t)=t/k$ preserves $F=x+y$ and reduces $G$ to $xy$, giving~\eqref{distlocal-family-B} with $\lambda=\mu=1$.

For $F=xy$ expand $G(x,z)=\sum_{j\ge0}a_j(z)x^j$. From~\eqref{distlocal-R} we have
\[
 \sum_{j\ge0}a_j(z)x^jy^j
 =\left(\sum_{i\ge0}a_i(z)x^i\right)
  \left(\sum_{j\ge0}a_j(z)y^j\right).
\]
Hence $a_j^2=a_j$ and $a_i a_j=0$ for $i\ne j$. Each holomorphic coefficient is identically zero or one, and at most one coefficient is nonzero. Condition $G(0,0)=0$ excludes $a_0\equiv1$. Thus $G=0$ or $G=x^n$ for an integer $n\ge1$. Neither satisfies~\eqref{distlocal-essential}. This completes the classification and proves automatic associativity of $G$ in the principal class.

It remains to check the final assertion. In family \eqref{distlocal-family-A} we have $F(t,t)=t$. This property is preserved by coordinate changes. Of the five normal forms of Lemma~\ref{distlocal-associative-normal}, only $x$ and $y$ satisfy it, contradicting essential dependence of $F$. Thus $F$ is not associative here. For~\eqref{distlocal-family-B} the difference of the two associative compositions is
\[
 F(F(x,y),z)-F(x,F(y,z))
 =(\lambda^2-\lambda)x+(\mu-\mu^2)z.
\]
Under $\lambda\mu\ne0$ it vanishes identically precisely when $\lambda=\mu=1$.
\end{proof}

\begin{proposition}[Residual equivalence]
\label{distlocal-residual}
Two pairs of family~\eqref{distlocal-family-A} are equivalent if and only if their functions $\varphi$ are related by the transformation
\[
 \varphi(t)\longmapsto c^{-1}\varphi(ct),\qquad c\in\CC^*.
\]
Two pairs of family~\eqref{distlocal-family-B} are equivalent if and only if their ordered parameter pairs $(\lambda,\mu)$ coincide. Pairs from different families are inequivalent.
\end{proposition}

\begin{proof}
A change preserving $G=x+y$ satisfies $h(x+y)=h(x)+h(y)$. Differentiating gives $h(t)=ct$, $c\ne0$. Substituting this change into $F$ gives the indicated action on $\varphi$.

Preserving $G=xy$ is equivalent to $h(xy)=h(x)h(y)$. Let $h(t)=\sum_{j\ge1}c_jt^j$, $c_1\ne0$. Comparing coefficients of $xy$ gives $c_1=c_1^2$, i.e., $c_1=1$; comparing those of $x^jy$, $j\ge2$ gives $c_j=0$. Thus $h(t)=t$, and both parameters are unchanged. Finally, the order of $G$ at the origin is one in family~\eqref{distlocal-family-A} and two in~\eqref{distlocal-family-B}, excluding equivalence between the families.
\end{proof}

\par\medskip\noindent\textit{The degenerate class}\par\smallskip

\begin{theorem}\label{distlocal-degenerate}
Suppose $F$ and $G$ are nonconstant, satisfy both distributive laws, at least one operation is associative, and condition~\eqref{distlocal-essential} fails. Then, after a simultaneous coordinate change, the pair belongs to one of the following three classes:
\begin{enumerate}
\item $F=x$ or $F=y$, and $G$ is an arbitrary nonconstant holomorphic germ with $G(0,0)=0$; \item $G=x$ or $G=y$, and $F$ is an arbitrary holomorphic germ with $F(t,t)=t$; \item $G=xy$, and $F=cx$ or $F=cy$, where $c\in\CC^*$.
\end{enumerate}
All these pairs satisfy the hypotheses of the theorem. The classes may overlap; in particular, the third class with $c=1$ belongs to the first.
\end{theorem}

\begin{proof}
If $F$ is associative, reduce it to a normal form of Lemma~\ref{distlocal-associative-normal}. The zero form is excluded by nonconstancy. For $F=x$ or $F=y$, both distributive laws are identities, giving the first class. For $F=x+y$, the calculation in the proof of Theorem~\ref{distlocal-main} gives $G=kxy$. Since $G$ is nonconstant, $k\ne0$, and this pair belongs to the principal class. For $F=xy$, the same proof gives from right distributivity $G=0$ or $G=x^n$, $n\ge1$. The latter would require $z^n=z^{2n}$ by left distributivity, which is impossible. The remaining case $G=0$ is excluded.

If $G$ is associative, normalize it. For $G=x$ right distributivity is an identity, while left distributivity is equivalent to $F(t,t)=t$. For $G=y$ the roles are reversed. This gives the second class. For $G=x+y$ we have already proved $F=x+\varphi(x-y)$; degeneracy occurs exactly for $F=x$ or $F=y$, belonging to the first class. For $G=xy$ we have $F=\lambda x+\mu y$. Degeneracy and nonconstancy mean that precisely one coefficient is nonzero, giving the third class. Thus the list is complete. Sufficiency follows from the same identities. Condition $F(t,t)=t$ in the second class itself ensures nonconstancy of $F$; equivalently, one can write $F=x+(x-y)A(x,y)$ with arbitrary holomorphic $A$.
\end{proof}

\begin{remark}[One-sided distributivity]
\label{distlocal-one-sided}
Two-sidedness is essential when associativity of $F$ is assumed initially. Already for $F=x+y$, right distributivity permits all $G=xq(y)$, and left distributivity all $G=yp(x)$. For example, $G=xy^2$ depends essentially on both variables and is right-distributive over addition but is not associative:
\[
 G(G(x,y),z)=xy^2z^2,\qquad
 G(x,G(y,z))=xy^2z^4.
\]
If instead $G$ is associative and depends essentially on both variables, Lemma~\ref{distlocal-associative-normal} implies that it is commutative. Right and left distributivity are then equivalent, and one condition suffices.
\end{remark}

\par\medskip\noindent\textit{Distributive pairs without assuming associativity}\par\smallskip

 Let $F,G$ be holomorphic germs at $(0,0)$, with $F(0,0)=G(0,0)=0$, depending essentially on both arguments. Both distributive laws $(R)$ and $(L)$ are assumed, but not associativity.

\begin{theorem}[Local normal forms]\label{thm:dist-all}
By a simultaneous invertible holomorphic coordinate change, any such pair can be reduced to one of the following forms:
\begin{align*}
\text{I.}\quad &F=\lambda x+\mu y,\quad G=xy,\qquad \lambda\mu\ne0;\\
\text{II.}\quad &F=x+\varphi(x-y),\quad G=x+y;\\
\text{III.}\quad &F=\lambda x+(1-\lambda)y,\quad G=kxy+bx+cy;\\
\text{IV.}\quad &F=x+(x-y)\psi((x-y)^m),\quad G=bx+cy.
\end{align*}
In II, $\varphi$ is holomorphic, $\varphi(0)=0$, $\varphi\not\equiv0,-t$. In III, $\lambda\notin\{0,1\}$ and $G$ is nonassociative. In IV, $b,c$ are roots of unity, not both equal to 1, $m$ is the least common multiple of their orders, and $\psi$ is a nonconstant holomorphic germ. All listed pairs satisfy both distributive laws. This is a list of normal forms, not a parametrization of pairwise inequivalent pairs. If $F(t,t)\not\equiv t$, only I with $\lambda+\mu\ne1$ is possible.
\end{theorem}

\begin{proof}
\emph{1. A two-sided absorbing zero.} Suppose $G(0,t)=G(t,0)=0$. Write $G(x,z)=b_n(x)z^n+O(z^{n+1})$, where $b_n\not\equiv0$, $n\ge1$. If the order of $F$ at the origin is $d$, then in $(R)$ the left side has order $n$ in $z$, and the right side has order at least $dn$. Hence $d=1$. Let the linear part of $F$ be $\lambda x+\mu y$. Then
\begin{equation}\label{new:bn}
 b_n(F(x,y))=\lambda b_n(x)+\mu b_n(y).
\end{equation}
Both coefficients are nonzero: otherwise differentiation with respect to the missing variable would contradict essential dependence of $F$. If $b_n(t)=Ct^r+O(t^{r+1})$, $C\ne0$, comparing the lowest-degree terms in \eqref{new:bn} gives $(\lambda x+\mu y)^r=\lambda x^r+\mu y^r$. For $r\ge2$ there is a nonzero mixed term on the left, so $r=1$. The coordinate $b_n$ linearizes $F$. In this coordinate, differentiating $(R)$ with respect to $x,y$ gives $G_{xx}=0$, while $(L)$ gives $G_{yy}=0$. The absorbing zero implies $G=kxy$, $k\ne0$, which a linear change reduces to I.

If $D(t)=F(t,t)\not\equiv t$, then $(R)$ implies $D(G(0,z))=G(0,z)$, whence $G(0,z)=0$ by the open mapping theorem. Similarly $G(z,0)=0$. This case has thus already been treated.

\emph{2. An idempotent diagonal.} Suppose $F(t,t)=t$. Differentiating $(R)$ with respect to $x$ on the diagonal gives $a(G(t,z))=a(t)$, where $a(t)=F_x(t,t)$; cancellation of $G_x$ is valid as an identity of germs. Differentiating with respect to $z$ gives $a'=0$. Thus $F_x(t,t)=\alpha$, $F_y(t,t)=1-\alpha$.

First suppose $\alpha(1-\alpha)\ne0$. For any translation $f$ of operation $G$ we have $f(F(x,y))=F(f(x),f(y))$. Differentiating twice with respect to $x$ on the diagonal, with $A(t)=F_{xx}(t,t)$, gives
\[
 \alpha(1-\alpha) f''=Af'-(A\circ f)(f')^2.
\]
Choose $h(0)=0$, $h'(0)=1$, $h''/h'=A/(\alpha(1-\alpha))$. Then $(h\circ f)''=(h''/h')(h\circ f)'$, whence $h\circ f=C_f h+D_f$. In coordinate $h$ both families of translations are affine, hence $G=kxy+bx+cy$.

If $\alpha=1$ (the case $\alpha=0$ follows by interchanging the arguments of $F$), since $F\ne x$ we have an expansion
\[
 F(t,t+w)=t+A_m(t)w^m+O(w^{m+1}),\quad m\ge2,\quad A_m\not\equiv0.
\]
Preservation of $F$ by translations implies $A_m(f(t))f'(t)^{m-1}=A_m(t)$. Both families of translations cannot fix zero, for otherwise Step 1 would give $\alpha(1-\alpha)\ne0$. If $d=\ord_0 A_m>0$, choose a generic translation with $A_m(f(0))\ne0$. Comparing orders gives $d=(m-1)\ord_0 f'$. Hence there exists a holomorphic germ $a$ with $a^{m-1}=A_m$. (It also exists for $d=0$.) Take $h'=a$, $h(0)=0$. The identities for the two families of translations imply
\[
 a(G)G_x=\zeta a(x),\quad a(G)G_y=\eta a(y),\qquad
 \zeta^{m-1}=\eta^{m-1}=1.
\]
The multipliers are constant because a finite product of holomorphic germs vanishes identically only if one factor does. Integration gives $h(G(x,y))=\zeta h(x)+\eta h(y)$. If $d>0$, the order $r$ of $h$ is greater than 1. Comparing the lowest-degree terms shows that $G$ has linear part $px+qy$, $pq\ne0$, and $(px+qy)^r=\zeta x^r+\eta y^r$, which is impossible. Hence $d=0$, and $h$ is a coordinate reducing $G$ to $\zeta x+\eta y$.

\emph{3. Classification after normalization.} For $k=0$, essential dependence means $bc\ne0$. Distributivity of $G=bx+cy$ is equivalent to equivariance of $F$ under simultaneous translations (with the same translation applied to the output) and the equalities $F(bx,by)=bF(x,y)$, $F(cx,cy)=cF(x,y)$. The translation condition follows from $(R)$ using the equality at $z=0$; the latter scaling condition follows from $(L)$ at $z=0$. Thus $F=x+\varphi(x-y)$, $\varphi(bt)=b\varphi(t)$, $\varphi(ct)=c\varphi(t)$. If $\varphi$ is linear, we obtain III or II. If it is nonlinear, comparison of power-series coefficients shows that $b,c$ are roots of unity and $\varphi(t)=t\psi(t^m)$. For $b=c=1$ we obtain II, otherwise IV.

For $k\ne0$ the right translation is $f_z(t)=(b+kz)t+cz$. Differentiating $F(f_z(x),f_z(y))=f_z(F(x,y))$ with respect to $z$ and changing to coordinates $u=f_z(x),v=f_z(y)$ for $b+kz\ne0$ gives
\begin{equation}\label{new:euler}
 (ku+bc)F_u+(kv+bc)F_v=kF+bc.
\end{equation}
This is an identity of germs by analytic continuation. If $bc=0$, it is Euler's equation and $F$ is linear. If $bc\ne0$ and, for example, $b\ne1$, then $F(bu,bv)=bF(u,v)$. Comparing \eqref{new:euler} at $(u,v)$ and $(bu,bv)$ gives $F_u+F_v=1$ and then again Euler's equation. The case $c\ne1$ is analogous. It remains to consider $b=c=1$: then $G=x+y+kxy$ is associative and locally conjugate to addition, giving II. For linear $F$ with idempotent diagonal, any such separately affine $G$ distributes over it. Its associator is
\[
 k(b-c)xz+b(b-1)x+c(1-c)z.
\]
In the principal class, the associative cases for $k\ne0$ reduce to $b=c=0$ (I) or $b=c=1$ (II). This completes the proof; the converses follow by substitution.
\end{proof}

The local normal forms of Theorem~\ref{thm:dist-all} imply that the distributing operation has complexity one and the operation over which it distributes has complexity at most two. Indeed, in normal coordinates, $G$ is linear, a product, or of the form $kxy+bx+cy$; when $k\ne0$, the latter expression is reduced to a product by independent affine gauge transformations. For $F$, it suffices to observe that $x+\varphi(x-y)$ has complexity at most two; this also applies to form IV. Essential dependence on both arguments excludes complexity zero. The pair $(x+y,xy)$ realizes the profile $(1,1)$, while $F=x+e^{x-y}-1$, $G=x+y$ realizes $(2,1)$, since $(\log(F_x/F_y))_{xy}\not\equiv0$.

Unlike complexity, rationality of the distributing operation in the original coordinate is not preserved by arbitrary local holomorphic coordinate changes. For example, near $(0,0)$ let
\[
 F(x,y)=\log\frac{e^x+e^y}{2},\qquad
 G(x,y)=\log(e^x+e^y-1),
\]
with logarithmic branches taking the value zero at the origin. The change $h(t)=e^t-1$ transforms the pair into $F=(x+y)/2$, $G=x+y$, so both distributive laws hold. However, $G$ is not rational: for generic fixed $y$, its partial derivative with respect to $x$, $e^x/(e^x+e^y-1)$, has infinitely many poles.

\par\medskip\noindent\textit{Globally meromorphic distributive pairs}\par\smallskip
\label{distglobal-section}

Consider two functions $F,G\in\mathcal{M}(\CC^2)$ depending essentially on both variables:
\[
 F_x\not\equiv0,\quad F_y\not\equiv0,\quad
 G_x\not\equiv0,\quad G_y\not\equiv0.
\]
We say that $G$ is right- and left-distributive over $F$ if the respective identities hold:
\begin{align}
 G(F(x,y),z)&=F(G(x,z),G(y,z)),\label{distglobal-right}\\
 G(z,F(x,y))&=F(G(z,x),G(z,y)).\label{distglobal-left}
\end{align}
Each identity is assumed on a nonempty open set where all substitutions are well-defined and holomorphic. Global meromorphic continuation of triple compositions is not assumed in advance. Below we classify such pairs when at least one of the functions $F,G$ is associative in the sense of Theorem~\ref{thm:main}. Local degenerate pairs were treated earlier in Theorem~\ref{distlocal-degenerate}. Here we classify the principal class; constant and one-variable operations are excluded by essential dependence.

\par\medskip\noindent\textit{The domain after a M\"obius change}\par\smallskip

Let $M$ be a M\"obius transformation. In the simultaneous coordinate change for both operations, put
\[
 u=M(x),\quad v=M(y),\quad p=M(\infty),\quad
 \Omega=\PP^1\setminus\{p\}.
\]
The normalized operations are meromorphic on $\Omega^2$. For finite $p$, their meromorphicity on all of $\CC^2$ is not asserted initially: the point $p$ is excluded from each variable, but $\infty\in\Omega$. Distributivity is preserved under simultaneous coordinate changes.

All differentiations below are first performed on a nonempty open domain of finite coordinates and valid substitutions. The resulting differential identities are meromorphic identities on the connected domain $\Omega^2$ and extend there by the identity theorem. Thus global meromorphicity of the original triple compositions need not be assumed.

\begin{lemma}\label{distglobal-endomorphisms}
Let $H\in\mathcal{M}(\Omega^2)$ and $H_u\not\equiv0$. If on a nonempty open domain
\[
 H(u+v,w)=H(u,w)+H(v,w),
\]
then $H(u,w)=uA(w)$, where $A\in\mathcal{M}(\Omega)$. If instead
\[
 H(uv,w)=H(u,w)H(v,w),
\]
then $H(u,w)=u^n$ for an integer $n\ne0$.
\end{lemma}

\begin{proof}
In the additive case, differentiation with respect to $u$ and $v$ gives $H_u(u,w)=H_u(v,w)$. Thus $H_{uu}=0$ on an open set and then on the entire domain of finite coordinates. Consequently, $H(u,w)=uA(w)+B(w)$. The coefficients are meromorphic on $\Omega$: they can be recovered from two generic fixed values of $u$. Substitution into the original identity gives $B=2B$, i.e., $B=0$.

In the multiplicative case, differentiate with respect to $u$ and $v$ and divide the resulting equalities at generic regular points. We have
\[
 \frac{uH_u(u,w)}{H(u,w)}
 =\frac{vH_u(v,w)}{H(v,w)}.
\]
Thus on $\Omega^2$ we have
\begin{equation}\label{distglobal-integer-exponent}
 uH_u(u,w)=n(w)H(u,w),\qquad n\in\mathcal{M}(\Omega).
\end{equation}
If $0\in\Omega$, then for generic $w$ the order of the meromorphic slice $u\mapsto H(u,w)$ at zero equals $n(w)$. If $0\notin\Omega$, then $p=0$ and $\infty\in\Omega$; here $n(w)$ is the negative of the order of the same slice at infinity. In both cases $n(w)$ takes integer values on an open parameter domain. An integer-valued holomorphic function is constant; by the identity theorem $n(w)=n\in\mathbb Z$ on all of $\Omega$.

From \eqref{distglobal-integer-exponent} we obtain $H(u,w)=C(w)u^n$: the ratio $H/u^n$ is independent of $u$ on the connected domain of finite nonzero coordinates. Substitution into the multiplicative identity gives $C=C^2$. Since $H_u\not\equiv0$, we have $C=1$ and $n\ne0$.
\end{proof}

\par\medskip\noindent\textit{Associativity of the operation over which the other distributes}\par\smallskip

\begin{theorem}\label{distglobal-associative-base}
Suppose $F,G\in\mathcal{M}(\CC^2)$ depend essentially on both variables, $F$ is associative, and both identities \eqref{distglobal-right}, \eqref{distglobal-left} hold. Then there exists a M\"obius transformation $N$ such that
\begin{equation}\label{distglobal-field-pair}
 \begin{split}
 F(x,y)&=N^{-1}\bigl(N(x)+N(y)\bigr),\\
 G(x,y)&=N^{-1}\bigl(N(x)N(y)\bigr).
 \end{split}
\end{equation}
In particular, both functions are rational and $G$ is automatically associative and commutative. Conversely, every pair \eqref{distglobal-field-pair} satisfies all the stated conditions.
\end{theorem}

\begin{proof}
By Theorem~\ref{thm:main}, a M\"obius change $M$ reduces $F$ either to $u+v$ or to $uv$. Put
\[
 H(u,v)=M\bigl(G(M^{-1}(u),M^{-1}(v))\bigr).
\]
The function $H$ is meromorphic on $\Omega^2$ and depends essentially on both variables. If normalized $F$ equals $uv$, right distributivity and Lemma~\ref{distglobal-endomorphisms} give $H(u,v)=u^n$, contradicting dependence on $v$.

The additive case remains. Right distributivity gives $H(u,v)=uA(v)$. Substitution into left distributivity gives
\[
 A(u+v)=A(u)+A(v)
\]
on a nonempty open domain. The same differentiation as in the additive part of the lemma yields $A(v)=\lambda v$. Essential dependence means $\lambda\ne0$. Thus
\[
 M(F)=M(x)+M(y),\qquad M(G)=\lambda M(x)M(y).
\]
With $N=\lambda M$ these equalities become \eqref{distglobal-field-pair}. Rationality, associativity of $G$, and the converse follow from the corresponding properties of addition and multiplication and preservation of functional identities under simultaneous conjugation.
\end{proof}

\par\medskip\noindent\textit{Associativity of the distributing operation}\par\smallskip

\begin{theorem}\label{distglobal-associative-distributor}
Suppose $F,G\in\mathcal{M}(\CC^2)$ depend essentially on both variables, $G$ is associative, and right distributivity \eqref{distglobal-right} holds. Then left distributivity holds automatically. Choose a M\"obius transformation $M$ reducing $G$ to addition or multiplication and put
\[
 p=M(\infty),\qquad \Omega=\PP^1\setminus\{p\},\qquad
 H(u,v)=M\bigl(F(M^{-1}(u),M^{-1}(v))\bigr).
\]
The complete list is as follows.

\smallskip \noindent\textup{(a)} If $M(G(x,y))=M(x)+M(y)$, then
\begin{equation}\label{distglobal-additive-family}
 H(u,v)=u+\varphi(u-v),\qquad
 \begin{cases}
 \varphi\in\mathcal{M}(\CC),&p=\infty,\\
 \varphi\in\CC(t),&p\ne\infty.
 \end{cases}
\end{equation}
Essential dependence is equivalent to $\varphi'\not\equiv0$ and $\varphi'\not\equiv-1$.

\smallskip \noindent\textup{(b)} If $M(G(x,y))=M(x)M(y)$, then
\begin{equation}\label{distglobal-multiplicative-family}
 H(u,v)=u\,r(v/u),\qquad r\in\CC(t),
\end{equation}
where $r$ is nonconstant and not of the form $ct$. The expression is understood as a rational function with its meromorphic continuation. Conversely, all these functions give the required pairs after the inverse coordinate change.
\end{theorem}

\begin{proof}
By Theorem~\ref{thm:main}, $G$ is rational and commutative. Hence right and left distributivity coincide. In the additive normalization the condition becomes
\begin{equation}\label{distglobal-translation-equivariance}
 H(u+t,v+t)=H(u,v)+t.
\end{equation}
Differentiation with respect to $t$ and continuation of the meromorphic identity give
\begin{equation}\label{distglobal-translation-pde}
 H_u+H_v=1.
\end{equation}
For $w=u-v$ this means that $H(u,u-w)-u$ is independent of $u$. Locally we obtain $H(u,v)=u+\varphi(u-v)$.

We justify global single-valuedness and meromorphicity of $\varphi$. Put $T=\Omega\cap\CC$. For each $w\in\CC$, the set of admissible finite $u$ such that $u,u-w\in T$ is the whole plane for $p=\infty$ and the plane with points $p,p+w$ deleted for finite $p$. This set is nonempty and connected. By \eqref{distglobal-translation-pde}, $H(u,u-w)-u$ is constant on its regular part and thus as a meromorphic function on the entire fiber. Near any $w_0$ choose a generic fixed $u_0$ so that $u_0,u_0-w$ remain in $T$ and restriction of the meromorphic function to the slice is defined. The formula
\[
 \varphi(w)=H(u_0,u_0-w)-u_0
\]
defines a meromorphic germ at $w_0$. Different such slices give identical germs: their values agree on generic regular fibers by connectedness of the fibers, and the identity theorem extends the equality. This constructs a single function $\varphi\in\mathcal{M}(\CC)$.

If $p$ is finite, then $\infty\in\Omega$. Hence for generic fixed finite $v_0\in\Omega$ the slice $u\mapsto H(u,v_0)$ is meromorphic at $u=\infty$. From
\[
 \varphi(u-v_0)=H(u,v_0)-u
\]
we obtain meromorphic continuation of $\varphi$ across infinity. Thus $\varphi$ is rational. If $p=\infty$, there is no such restriction. This proves \eqref{distglobal-additive-family}.

Turn to the multiplicative normalization. Distributivity becomes
\begin{equation}\label{distglobal-scaling-equivariance}
 H(tu,tv)=tH(u,v).
\end{equation}
Differentiation with respect to $t$ and use of the equality itself give
\begin{equation}\label{distglobal-euler-pde}
 uH_u+vH_v=H.
\end{equation}
First suppose $p\ne0$. Then $(0,0)\in\Omega^2$, and the meromorphic germ $H$ can be written as $P/Q$ with nonzero holomorphic $P,Q$. Let $P_m,Q_n$ be their first nonzero homogeneous components. Equation~\eqref{distglobal-euler-pde} implies homogeneity $H(tu,tv)=tH(u,v)$ first for $t$ near one and then as a meromorphic identity in $t$ for small $u,v$. For generic fixed $u,v$ as $t\to0$ we have
\[
 tH(u,v)=t^{m-n}
 \left(\frac{P_m(u,v)}{Q_n(u,v)}+O(t)\right).
\]
Comparing orders and leading coefficients gives
\[
 m-n=1,\qquad H(u,v)=\frac{P_m(u,v)}{Q_n(u,v)}.
\]
Consequently, $H$ is a rational homogeneous function of degree one. Equality with this rational function extends from a neighborhood of the origin to the connected domain $\Omega^2$.

If $p=0$, the origin is excluded but $(\infty,\infty)\in\Omega^2$. Consider the meromorphic germ
\[
 K(a,b)=\frac{1}{H(1/a,1/b)}
\]
near $(0,0)$. Since $H$ is nonconstant, this is a well-defined meromorphic germ. From \eqref{distglobal-scaling-equivariance}, or directly from \eqref{distglobal-euler-pde}, we obtain $K(sa,sb)=sK(a,b)$. The preceding argument proves rationality of $K$ and therefore of $H$.

Every rational homogeneous function of degree one has the form $H(u,v)=u r(v/u)$: put $r(t)=H(1,t)$ and use homogeneity on a generic domain. The formulas
\[
 H_u=1+\varphi'(u-v),\quad H_v=-\varphi'(u-v)
\]
in the additive case and
\[
 H_u=r(v/u)-(v/u)r'(v/u),\quad H_v=r'(v/u)
\]
in the multiplicative case give the stated conditions of essential dependence. Finally, direct substitution into \eqref{distglobal-translation-equivariance} and \eqref{distglobal-scaling-equivariance} proves the converse. For finite $p$ all normalized functions are rational, and for $p=\infty$ the additive normalization is affine; thus returning to the original coordinate indeed gives functions in $\mathcal{M}(\CC^2)$.
\end{proof}

\begin{corollary}\label{distglobal-completeness}
Theorem~\ref{distglobal-associative-distributor} describes all globally meromorphic two-sided distributive pairs in which at least one operation is associative. Under these hypotheses $G$ is always associative.
\end{corollary}

\begin{proof}
If $G$ is associative, the stated theorem applies. If $F$ is associative, associativity of $G$ follows from Theorem~\ref{distglobal-associative-base}.
\end{proof}

\par\medskip\noindent\textit{Consequences and examples}\par\smallskip

\begin{corollary}\label{distglobal-rationality}
Under the hypotheses of Theorem~\ref{distglobal-associative-distributor}, $F$ is rational except possibly when $G(x,y)=x+y+\beta$. In that case the full answer is
\[
 F(x,y)=x+\varphi(x-y),\qquad
 \varphi\in\mathcal{M}(\CC),\quad
 \varphi'\not\equiv0,\quad \varphi'\not\equiv-1.
\]
\end{corollary}

\begin{proof}
Rationality in the multiplicative case has already been proved. In the additive case a nonrational $\varphi$ is possible only for $M(\infty)=\infty$, i.e., affine $M(t)=at+b$. Then $G=x+y+b/a$, and \eqref{distglobal-additive-family}, after renaming the one-variable function, gives the stated formula for $F$. Conversely, that formula satisfies distributivity for every admissible $\beta$.
\end{proof}

\begin{corollary}\label{distglobal-entire-field-pair}
If in Theorem~\ref{distglobal-associative-base} the function $F$ is entire, then $G$ is entire as well, and the complete list is
\[
 F(x,y)=x+y+\beta,\qquad
 G(x,y)=-\beta+\lambda(x+\beta)(y+\beta),
 \quad \lambda\ne0.
\]
\end{corollary}

\begin{proof}
By Theorem~\ref{thm:main}, the entire associative $F$ has additive or multiplicative form. The multiplicative case was excluded in the proof of Theorem~\ref{distglobal-associative-base}. For $F=x+y+\beta$, the affine change $u=x+\beta$ reduces distributivity to the additive case. Then the normalized second operation equals $\lambda uv$, giving the stated formula.
\end{proof}

\begin{corollary}\label{distglobal-both-associative}
If both operations are associative and form a two-sided distributive pair, the distributing operation $G$ is of multiplicative type. In normalization $G(u,v)=uv$, operation $F$ has exactly one of the following two forms:
\[ F(u,v)=u+v\qquad\text{or}\qquad F(u,v)=\frac{uv}{u+v}. \]
\end{corollary}

\begin{proof}
By Theorem~\ref{distglobal-associative-base}, operation $G$ is M\"obius-conjugate to multiplication. Choose that normalization. By Theorem~\ref{distglobal-associative-distributor}, normalized $F$ is rational, so both normalized operations can be considered on all of $\CC^2$. Applying Theorem~\ref{distglobal-associative-base} again gives a M\"obius transformation $N$ such that
\[
 N(uv)=N(u)N(v),\qquad
 F(u,v)=N^{-1}(N(u)+N(v)).
\]
The one-variable argument in the multiplicative part of Lemma~\ref{distglobal-endomorphisms} gives $N(u)=u^n$. The M\"obius property means $n=1$ or $n=-1$. These cases give the sum and function $uv/(u+v)$, respectively. Both laws are indeed associative and satisfy distributivity of $uv$ over them.
\end{proof}

\begin{remark}\label{distglobal-examples}
The pair
\[
 F(x,y)=\frac{xy}{x+y},\qquad G(x,y)=xy
\]
shows that the global classification includes an associative first operation that is not holomorphic at the origin. The simultaneous change $N(t)=1/t$ transforms this pair into addition and multiplication.

The pair
\[
 F(x,y)=x+\exp(x-y)-1,\qquad G(x,y)=x+y
\]
consists of entire functions depending essentially on both variables, with $F(0,0)=G(0,0)=0$. Distributivity follows from $F(x+z,y+z)=F(x,y)+z$ although $F$ is not rational.

Finally, for any integer $m\ge2$, the pair
\[
 F(x,y)=\frac{y^m}{x^{m-1}},\qquad G(x,y)=xy
\]
satisfies distributivity because $F$ is homogeneous of degree one. The degree of this rational $F$, defined as the maximum of the total degrees of its reduced numerator and denominator, equals $m$. Thus without associativity of the first operation, degrees of rational distributive pairs are unbounded.
\end{remark}

\par\medskip\noindent\textit{Without assuming associativity: a partial global result}\par\smallskip

\begin{corollary}
Suppose $F,G\in\mathcal{M}(\CC^2)$ satisfy weak two-sided distributivity. If there is a common finite ordinary idempotent $p$ and $F(t,t)\not\equiv t$ as a germ at $p$, then the pair is M\"obius-conjugate to $(\lambda x+\mu y,xy)$, $\lambda\mu\ne0$, $\lambda+\mu\ne1$; both functions are rational.
\end{corollary}
\begin{proof}
The distributivity identities continue to the common point: on the connected domain where the inner compositions have finite holomorphic values, the outer compositions are meromorphic (the substitution maps are dominant by essential dependence). Connectedness follows as in Lemma~\ref{lem:domain} by removing proper analytic subsets. By Theorem~\ref{thm:dist-all}, $G$ is locally associative and $p$ is an absorbing idempotent. Theorem~\ref{thm:main} reduces $G$ to multiplication by a M\"obius change with $p\mapsto0$: the additive type is excluded by the vanishing derivatives at $(p,p)$, and the two absorbing idempotents of multiplication are interchanged by inversion. Normalized $F$ is holomorphic at the origin and homogeneous of degree one by distributivity. Hence it is linear; the identity extends meromorphically. The restriction on the sum of coefficients follows from the diagonal.
\end{proof}

\section{Infinitesimal symmetries and global classification}\label{ext:global}

In this section $F,G\in\mathcal{M}(\CC^2)$, with $F_xF_yG_xG_y\not\equiv0$. Only the two identities
\begin{align}
 G(F(x,y),z)&=F(G(x,z),G(y,z)),\label{ext:R}\\
 G(z,F(x,y))&=F(G(z,x),G(z,y)).\label{ext:L}
\end{align}
are assumed. Each is initially required on a nonempty open set of valid holomorphic compositions. Neither associativity nor a common idempotent is assumed. The main result follows from the small dimension of the symmetry algebra of $F$ and a separate analysis of entire $F$.

\par\medskip\noindent\textit{Statement of the global theorem}\par\smallskip

\begin{theorem}[Global normal forms]\label{ext:classification}
Under the stated hypotheses there is a M\"obius coordinate $u=M(x)$, $v=M(y)$ in which the pair of normalized operations has one of the following forms:
\begin{align*}
 \mathrm{A}.\quad &F(u,v)=u+\varphi(u-v),\quad
                  G(u,v)=bu+cv+d;\\
 \mathrm{B}.\quad &F(u,v)=\lambda u+(1-\lambda)v,\quad
                  G(u,v)=kuv+bu+cv+d;\\
 \mathrm{C}.\quad &F(u,v)=ur(v/u),\quad
                  G(u,v)=\kappa u^m v^n.
\end{align*}
In A: $bc\ne0$, $\varphi\in\mathcal{M}(\CC)$, $\varphi'\not\equiv0,-1$, and
\begin{equation}\label{ext:resonance}
 \varphi(bt)=b\varphi(t),\qquad \varphi(ct)=c\varphi(t).
\end{equation}
If $M(\infty)\ne\infty$, then $\varphi$ is rational. In B: $\lambda\notin\{0,1\}$, $k\ne0$; $b,c,d$ are arbitrary. In C: $\kappa\ne0$, $m,n\in\mathbb Z\setminus\{0\}$, $r\in\CC(t)$ is nonconstant and not of the form $at$, and
\begin{equation}\label{ext:power}
 r(t^m)=r(t)^m,\qquad r(t^n)=r(t)^n.
\end{equation}
Conversely, all these pairs, after the inverse M\"obius change (with the stated restriction in A), are globally meromorphic two-sided distributive pairs. The families may overlap.
\end{theorem}

In particular, the distributing operation $G$ is always rational. If $F$ is not rational, then in the original coordinate $G$ is affine and $F=x+\varphi(x-y)$ with meromorphic $\varphi$. We begin the proof with several lemmas.

\par\medskip\noindent\textit{Domains of composition and the symmetry algebra}\par\smallskip

\begin{lemma}\label{ext:domains}
Each identity \eqref{ext:R}, \eqref{ext:L} extends meromorphically to the common domain of finite holomorphic values of its inner functions. In particular, for generic parameters $z$ the nonconstant meromorphic slices $f_z(t)=G(t,z)$ and $g_z(t)=G(z,t)$ preserve $F$:
\begin{equation}\label{ext:endomorphism}
 f(F(x,y))=F(f(x),f(y)).
\end{equation}
For each slice the identity holds on the common domain of finite holomorphic values of the inner functions in $\CC^2$.
\end{lemma}
\begin{proof}
The domain of finite holomorphic values of a meromorphic function is the complement of the support of its polar divisor; its indeterminacy points lie in that support. On the common domain of finite holomorphic values of the inner functions, substitution maps are holomorphic and dominant: for example, $(x,y,z)\mapsto(G(x,z),G(y,z))$ has rank two on an open set because $G_x\not\equiv0$. Thus both outer compositions are meromorphic there: substituting into a local quotient of holomorphic functions does not make the denominator identically zero. The domain is connected, since a proper complex analytic subset is removed. The identity theorem proves the claim. A parameter slice not contained entirely in the polar set is meromorphic on the entire plane; nonconstancy follows from essential dependence. To select generic parameters, fix a generic point of the other argument and exclude poles and zeros of the relevant partial derivative on the resulting slice. The identity for generic slices follows by restriction to the regular domain and continuation.
\end{proof}

Define the complex Lie algebra of infinitesimal symmetries
\[
 {\mathfrak s}(F)=\{v(t)\partial_t:\ v\in \mathcal{M}(\CC),\quad
 v(F)=F_xv(x)+F_yv(y)\}.
\]
The last identity is understood on the domain of finite holomorphic values of $F$, not a priori on all of $\CC^2$.

\begin{lemma}\label{ext:dimension}
For $F$ we have $\dim {\mathfrak s}(F)\le2$.
\end{lemma}
\begin{proof}
Differentiating the defining equality with respect to $x,y$ and eliminating $v'(F)$ yields
$$
 v'(x)-v'(y)=\left(\frac{F_{xy}}{F_y}-\frac{F_{xx}}{F_x}\right)v(x)\\
 +\left(\frac{F_{yy}}{F_y}-\frac{F_{xy}}{F_x}\right)v(y).
$$
For any finite-dimensional linear space of such fields, choose generic $x_0,y_0$ where everything is regular. Fixing $y=y_0$ gives a linear ordinary differential equation for $v(x)$; the values $v(x_0),v(y_0),v'(y_0)$ determine its solution uniquely. Thus the dimension is at most three. The space is closed under the Lie bracket, since diagonal fields on $\CC^2$ are related by $F$ to the corresponding fields on the line, and brackets of related fields are related.

We exclude dimension three. Here is an elementary proof of the required fact about three-dimensional Lie algebras of vector fields on the line. At a generic point $t_0$, all fields are holomorphic and one does not vanish. A field with a zero of order $l$ and its successive brackets with a field nonvanishing at $t_0$ give $l+1$ fields of distinct orders. Hence $l\le2$ and the map to the space of 2-jets at $t_0$ is an isomorphism. Choose a field $E$ with a simple zero and derivative 1 at $t_0$. A holomorphic coordinate $s$ reduces it to $s\partial_s$ (if its coefficient is $e(t)=(t-t_0)+O((t-t_0)^2)$, solve $s'/s=1/e$). A field $Q$ with a double zero satisfies $[E,Q]=Q$, since the subspace of fields with a double zero is one-dimensional; hence, up to a factor, $Q=s^2\partial_s$. For a field $P=p(s)\partial_s$ with $p(0)\ne0$, we have $[E,P]+P=sp'(s)\partial_s$ in the linear span of $E,Q$. Thus $p(s)=p_0+p_1s+p_2s^2$. Subtracting multiples of $E,Q$ gives the basis $\partial_s,s\partial_s,s^2\partial_s$. All three fields are linear combinations of the original global fields; thus their coefficients $v_0,v_1,v_2$ satisfy the global meromorphic identities $h=v_1/v_0$, $v_2=h^2v_0$, $v_0h'=1$.

For these fields the defining identities give
\[
 1=A+B,\qquad h(F)=Ah(x)+Bh(y),\qquad
 h(F)^2=Ah(x)^2+Bh(y)^2,
\]
where $A=F_xv_0(x)/v_0(F)$, $B=F_yv_0(y)/v_0(F)$. Hence $AB(h(x)-h(y))^2=0$, which is impossible: $A,B$ do not vanish identically and $h$ is nonconstant. Dimension three is excluded.
\end{proof}

\begin{lemma}\label{ext:fields}
Under conditions \eqref{ext:R}, \eqref{ext:L}, for generic $z$ the algebra ${\mathfrak s}(F)$ contains the fields with coefficients
\begin{equation}\label{ext:VW}
 V_z(t)=\frac{G_y(t,z)}{G_x(t,z)},\qquad
 W_z(t)=\frac{G_x(z,t)}{G_y(z,t)}.
\end{equation}
In particular, $1\le\dim {\mathfrak s}(F)\le2$.
\end{lemma}
\begin{proof}
Differentiate \eqref{ext:R} with respect to $x,y,z$. Eliminating the partial derivatives of the outer $F$ from the third equality by the first two gives
\[
 \frac{G_y(F,z)}{G_x(F,z)}=F_x\frac{G_y(x,z)}{G_x(x,z)}
                         +F_y\frac{G_y(y,z)}{G_x(y,z)}.
\]
The left distributive identity gives the analogous result for $W_z$. Slices of the partial derivatives are meromorphic for generic $z$, and the resulting equalities extend to the domain of finite holomorphic values of $F$. Essential dependence of $G$ on both variables ensures that these fields are nontrivial for generic parameters.
\end{proof}

\begin{remark}\label{ext:onedim-cl}
If $\dim{\mathfrak s}(F)=1$, then \eqref{ext:VW} immediately implies that $G$ has complexity one. Indeed, if the algebra is generated by $v(t)\partial_t$, then $G_y/G_x=A(y)v(x)$ and $G_x/G_y=B(x)v(y)$. Hence $G_y/G_x=Cv(x)/v(y)$, $C\ne0$, and locally $G(x,y)=K(h(x)+Ch(y))$, where $h'=1/v$.
\end{remark}

\par\medskip\noindent\textit{The case of a nonempty polar divisor of the first operation}\par\smallskip

\begin{lemma}\label{ext:rationalfields}
If $F$ has a pole, all fields $v(t)\partial_t\in{\mathfrak s}(F)$ are rational.
\end{lemma}
\begin{proof}
The equality $v(F)=F_xv(x)+F_yv(y)$ on the domain of finite holomorphic values of $F$ has a globally meromorphic right side. Choose a generic smooth point of the polar divisor and a transverse holomorphic curve on which the right side is meromorphic. After changing the local parameter, $F(s)=s^{-l}$, $l\ge1$. We have $v(s^{-l})=R(s)$ with $R$ meromorphic at zero. The Laurent series of $R$ is invariant under $s\mapsto\zeta s$, $\zeta^l=1$, so it contains only powers divisible by $l$. Thus $v(1/u)$ is meromorphic at $u=0$. The function $v$ is meromorphic on the sphere and therefore rational.
\end{proof}

\par\medskip\noindent\textit{A two-dimensional algebra.}\par\smallskip
A two-dimensional Lie algebra of vector fields on the line is nonabelian: commutation of two nonzero fields would imply that their coefficient ratio is constant. Choose a basis $[v_0\partial_t,v_1\partial_t]=v_0\partial_t$. Then the rational function $h=v_1/v_0$ satisfies $v_0h'=1$. In local coordinates $X=h(x),Y=h(y)$, denoting normalized $F$ by $P$, the symmetries give
\[
 P_X+P_Y=1,\qquad XP_X+YP_Y=P.
\]
The first equation gives $P=X+\varphi(X-Y)$, the second $t\varphi'(t)=\varphi(t)$. Thus for some $\lambda\notin\{0,1\}$
\begin{equation}\label{ext:affineh}
 h(F(x,y))=\lambda h(x)+(1-\lambda)h(y).
\end{equation}
The equality extends meromorphically because $h$ is rational.

We show that $h$ is M\"obius. For generic $y$, $f_y(t)=F(t,y)$ is nonconstant, meromorphic, and satisfies $h\circ f_y=\lambda h+(1-\lambda)h(y)$. It is rational: otherwise the great Picard theorem at infinity would contradict finiteness of its fibers over any three distinct values $w$, since $h(f_y)=\lambda h+(1-\lambda)h(y)$ is nonconstant and rational. Comparing degrees gives $\deg h\cdot\deg f_y=\deg h$, i.e., $\deg f_y=1$. If $\deg h>1$, the finite set of critical values of $h$ has at least one finite point (otherwise Riemann--Hurwitz would give $2\deg h-2\le\deg h-1$). Since precomposition with a M\"obius map does not change critical values, equality \eqref{ext:affineh} makes this set invariant under all $w\mapsto\lambda w+(1-\lambda)h(y)$. Nonconstancy of $h(y)$ and $1-\lambda\ne0$ make this impossible. Hence $\deg h=1$.

In M\"obius coordinate $h$ we have $F=\lambda x+(1-\lambda)y$. Differentiating the right and left identities twice in the relevant independent variables gives $G_{xx}=G_{yy}=0$ first on an open set and then meromorphically. Hence $G=kxy+bx+cy+d$ in the normalized coordinate. For $k\ne0$ this is B, and for $k=0$ it is A. Here and below equations in M\"obius coordinates are understood on $\Omega^2$, where $\Omega=\mathbb P^1\setminus\{M(\infty)\}$; rational expressions automatically extend to the sphere in each argument as rational functions.

\par\medskip\noindent\textit{A one-dimensional algebra.}\par\smallskip
Let $\mathfrak s(F)=\CC v(t)\partial_t$. The form $\omega=dt/v(t)$ is rational. For a generic nonconstant slice $f$ of operation $G$ preserving $F$, the field
\[
 \widetilde v(t)\partial_t=\frac{v(f(t))}{f'(t)}\partial_t
\]
also belongs to $\mathfrak s(F)$. Indeed, on a generic regular domain differentiate \eqref{ext:endomorphism} with respect to $x,y$ and use the defining identity for $v$ at the pair $(f(x),f(y))$; dividing by $f'(F)$ gives exactly the identity for $\widetilde v$. Rationality of $v$ ensures global meromorphicity of $\widetilde v$. Hence
\begin{equation}\label{ext:formsim}
 f^*\omega=c_f\omega,\qquad c_f\ne0.
\end{equation}

\begin{lemma}\label{ext:formclass}
Let $\omega$ be a nonzero rational form on the sphere and $D=\supp\operatorname{div}\omega$. If $|D|\ge3$, only finitely many nonconstant meromorphic maps $f:\CC\to\mathbb P^1$ satisfy \eqref{ext:formsim}. For $|D|\le2$ there is a M\"obius coordinate $w=M(t)$ in which, up to nonzero constants, the following forms and maps $H=M\circ f\circ M^{-1}$ are possible:
\[
\begin{array}{c|c}
 \omega&H(w)\\ \hline
 dw & aw+b,\ a\ne0\\
 dw/w & aw^j,\ a\ne0,\ j\in\mathbb Z\setminus\{0\}\\
 w^l\,dw,\quad l\notin\{-2,-1,0\} & aw,\ a\ne0.
\end{array}
\]
In the last row there are exactly two points in the support.
\end{lemma}
\begin{proof}
If $f(t)=p$ and the local degree of $f$ at $t$ is $e$, then $\ord_t(f^*\omega)=e(\ord_p\omega+1)-1$. For $p\in D$ this number is nonzero and has the same sign as $\ord_p\omega$. Hence $f^{-1}(D)\subset D\cap\CC$. For $|D|\ge3$, the great Picard theorem gives rationality of $f$. The inclusion now holds on the whole sphere. For degree $d$ the ramification contribution over $D$ is at least $(d-1)|D|$, which is impossible by Riemann--Hurwitz for $d>1$. The M\"obius transformations preserving $D$ form a finite group.

Since the degree of the divisor is $-2$, the support is nonempty. If it consists of one point, send it to infinity, giving $\omega=c\,dw$. Integration yields the first row. If there are two points, send them to $0,\infty$, giving $c w^l\,dw$. For $l=-1$ we have $dH/H=c_f\,dw/w$. The function $H$ is meromorphic on $\Omega=\mathbb P^1\setminus\{M(\infty)\}$, which contains at least one of $0,\infty$. The order there (with a minus sign at $\infty$) gives $c_f=j\in\mathbb Z$, and integration gives $H=aw^j$. For $l\ne-1$ put $N=l+1$. Two support points mean $|N|\ge2$. Integration gives $H^N=c_fw^N+B$. If $B\ne0$, the right side has $|N|$ simple zeros on the sphere, at least one in $\Omega$. This contradicts meromorphicity of $H^N$. Hence $B=0$ and $H=aw$. The proof covers negative $N$ as well.
\end{proof}

A nonconstant analytic family of slices of $G$ cannot consist of finitely many functions: for example, evaluate them at a generic fixed argument. Thus $|D|\ge3$ is excluded. The last row of Lemma~\ref{ext:formclass} is also impossible: both families of slices would be scalar multiplications, yielding $G(u,v)=\kappa uv$ in coordinate $M$. In that coordinate the fields \eqref{ext:VW} generate $u\partial_u$; its transfer to the original coordinate is rational and belongs to $\mathfrak s(F)$. By one-dimensionality the form $\omega$ would be proportional to $du/u$, contradicting the last row.

Under the M\"obius change $u=M(x)$, the coefficient $G_y(x,z)/G_x(x,z)$ becomes $M'(x)G_y(x,z)/G_x(x,z)$. The ratio of partial derivatives of the normalized operation differs from this coefficient only by the factor $1/M'(z)$, constant in $x$. Thus formula \eqref{ext:VW} applies in the new coordinate to the transported algebra.

In the first row of the lemma both families of slices are affine, so $G(u,v)=kuv+bu+cv+d$. The field $\partial_u$ generates the algebra in this coordinate, hence $k=0$: for $k\ne0$ the ratio $G_v/G_u=(ku+c)/(kv+b)$ depends on $u$ and is not a constant multiple of $1$ as a function of $u$. The identity for $\partial_u$ yields $F_u+F_v=1$. Hence $F=u+\varphi(u-v)$, where $\varphi$ is single-valued and meromorphic on $\CC$: fibers $u-v=w$ in the finite coordinates of $\Omega^2$ are planes with at most two points removed and thus connected. Local meromorphic functions $\varphi$ can be obtained from generic slices $\varphi(w)=F(u_0,u_0-w)-u_0$; they glue by the identity theorem on regular fibers. If $M(\infty)$ is finite, then $\infty\in\Omega$; fixing generic finite $v_0$, we see that $\varphi(u-v_0)=F(u,v_0)-u$ is meromorphic at $u=\infty$. Thus $\varphi$ is rational. Substitution into both identities gives precisely \eqref{ext:resonance}.

In the second row of the lemma every generic slice is a monomial. The exponents are constant in the parameter: for instance, $uG_u/G$ is an integer for generic parameters, and hence is constant as a meromorphic function. Similarly for $vG_v/G$. Thus $G=\kappa u^mv^n$, $mn\ne0$. The identity for $u\partial_u$ gives $uF_u+vF_v=F$. If $0\in\Omega$, write the germ $F=P/Q$ at $(0,0)$ with holomorphic $P,Q$. Let $P_a,Q_b$ be the first nonzero homogeneous parts. Euler's equation yields $F(su,sv)=sF(u,v)$ locally for $s$ near one and then for small nonzero $s$ as a meromorphic identity in one variable. Comparing leading terms as $s\to0$ gives $a-b=1$, $F=P_a/Q_b$. If $0\notin\Omega$, then $\infty\in\Omega$; the same argument applies to the germ $1/F(1/u,1/v)$, which is also homogeneous of degree one. Thus $F$ is rational and homogeneous of degree one, i.e., $F(u,v)=ur(v/u)$ with $r\in\CC(t)$. Substitution into \eqref{ext:R}, \eqref{ext:L} gives \eqref{ext:power}. All normal forms in the polar case have been obtained.

\par\medskip\noindent\textit{An entire first operation: excluding poles of the second}\par\smallskip

\begin{lemma}\label{ext:entireG}
Under the hypotheses of Theorem~\ref{ext:classification}, if $F$ is entire, then $G$ is entire as well.
\end{lemma}
\begin{proof}
Suppose otherwise. By Lemma~\ref{ext:domains} we may choose a generic nonconstant meromorphic slice $f$ of operation $G$ with a finite pole $p$ such that $f$ satisfies \eqref{ext:endomorphism}. Indeed, at a smooth point of the polar divisor of $G$ at least one of the two projections of the divisor onto a parameter axis is a submersion, and generic transverse slices have a pole.

\emph{Step 1. Polynomiality of $F$.} For generic fixed $y$ the left side of \eqref{ext:endomorphism} is meromorphic in $x$ because $F(x,y)$ is entire and nonconstant. Thus $F(f(x),f(y))$ extends meromorphically at $x=p$. If $f$ has a pole at $p$ of order $s$, a change of local parameter gives $f=\tau^{-s}$. Comparing Laurent series (as in Lemma~\ref{ext:rationalfields}) shows that the entire function $u\mapsto F(u,f(y))$ is meromorphic at infinity and hence polynomial. Generic values of $f(y)$ contain an open disc. Expand $F(u,v)=\sum_{j\ge0}a_j(v)u^j$ with entire $a_j$. On a closed disc inside that open disc consider the closed sets $E_N=\{v:a_j(v)=0\text{ for all }j>N\}$. Their union is the entire closed disc; by the Baire category theorem one has nonempty interior. The identity theorem gives $a_j\equiv0$ for all $j>N$. The analogous argument in the other variable gives a uniform degree bound in $v$. Thus $F$ is a polynomial. Denote its degrees in the first and second variables by $d,e$; both are positive.

\emph{Step 2. A common absorbing element.} As $x\to p$ with generic $y$ the right side of \eqref{ext:endomorphism} has a pole: the leading coefficient in the first argument of $F(u,f(y))$ is nonzero. Thus $F(p,y)$ is a pole of $f$. Since poles are discrete, $F(p,y)$ is constant; similarly $F(x,p)$ is constant. Their values coincide at $x=y=p$; denote them by $c$. The point $c$ is also a pole of $f$. Repeating the argument for $c$ gives $F(c,y)=F(x,c)=c'$ for some $c'$. But $F(p,c)=c= c'$. Thus
\[
 F(p,y)=F(x,p)=c,\qquad F(c,y)=F(x,c)=c.
\]
Let the order of the pole of $f$ at $c$ be $s_c$. As $x\to c$ for generic $y$, comparing pole orders in \eqref{ext:endomorphism} gives
\[
 s_c\ord_{x=c}(F(x,y)-c)=s_c d.
\]
Hence $F(x,y)-c$ is divisible by $(x-c)^d$; this is a polynomial identity because all lower-degree coefficients vanish for generic $y$. Similarly it is divisible by $(y-c)^e$. The degree bounds now give
\[
 F(x,y)=c+K(x-c)^d(y-c)^e,\qquad K\ne0.
\]

\emph{Step 3. Too few endomorphisms.} In an affine coordinate centered at $c$, every nonconstant meromorphic slice $g$ of operation $G$ satisfies
\[
 g(Kx^dy^e)=Kg(x)^dg(y)^e.
\]
Taking logarithmic derivatives with respect to $x$ and $y$ and multiplying by $x/d$ and $y/e$, respectively, gives
\[
 \frac{xg'(x)}{g(x)}=\frac{yg'(y)}{g(y)}.
\]
Thus $g(t)=At^j$, $j\in\mathbb Z\setminus\{0\}$ (integrality follows from meromorphicity at zero), and $A^{d+e-1}=K^{j-1}$. Since $d+e-1\ge1$, there are at most countably many such functions. At a fixed generic argument, their values also form an at most countable set. But for a generic fixed argument, essential dependence of $G$ gives a nonconstant holomorphic function of the parameter on a disc of generic parameters. Its image is open and cannot be countable. This is a contradiction. Hence the polar divisor of $G$ is empty, so $G$ is holomorphic on $\CC^2$.
\end{proof}

\par\medskip\noindent\textit{Auxiliary results on entire functions}\par\smallskip

We will use Lemma~\ref{lem:iterate} on entire functions whose second iterate has no fixed points. We also need the following result.

\begin{lemma}[Semiconjugacy rigidity]\label{ext:semiconj}
Let $h,f$ be nonconstant entire functions and suppose
\begin{equation}\label{ext:semieq}
 h\circ f=T\circ h,\qquad T(w)=aw+b,\quad a\ne0.
\end{equation}
Then $f$ is affine.
\end{lemma}
\begin{proof}
We use a classical fact of holomorphic dynamics: for a nonlinear entire function, its Julia set is nonempty, perfect, and the closure of its repelling periodic points (see \cite[\S\S~3.3, 3.4, Theorem~4]{Bergweiler1993}). In particular, repelling periodic points have a finite accumulation point. Suppose $f$ is nonlinear. From \eqref{ext:semieq}, induction gives $h\circ f^j=T^j\circ h$ for all $j\ge1$, where superscripts denote iterates. If $T$ has infinite order, all periodic points of $f$ map to the fixed-point set of $T$: for a nonzero translation this is empty, and for an affine map with multiplier not a root of unity it consists of one point. The first case contradicts existence of periodic points; the second contradicts their accumulation and nonconstancy of $h$. If $T$ has finite order $N$, then $h\circ f^N=h$. Choose a repelling periodic point $p$ of $f$ and an integer $j$ divisible by both its period and $N$. Then $f^j(p)=p$, $|(f^j)'(p)|>1$, but comparing the first nonzero terms of $h(f^j(t))-h(p)$ and $h(t)-h(p)$ gives $((f^j)'(p))^r=1$, where $r\ge1$ is the zero order of $h(t)-h(p)$. This is impossible. Hence $f$ is affine.
\end{proof}

\par\medskip\noindent\textit{The diagonal map of an entire operation}\par\smallskip

By Lemma~\ref{ext:entireG} both functions are now entire, and \eqref{ext:R}, \eqref{ext:L} are global holomorphic identities. Set $D(t)=F(t,t)$. Distributivity gives
\begin{equation}\label{ext:diagonalcomm}
 G(D(x),y)=D(G(x,y))=G(x,D(y)).
\end{equation}

\par\medskip\noindent\textit{The case $D\not\equiv\id$ with a fixed point.}\par\smallskip
The fixed-point set of $D$ is discrete and nonempty. If $p$ belongs to it, then \eqref{ext:diagonalcomm} implies that $G(p,y)$ and $G(x,p)$ take values in this discrete set. Thus both slices are constant and agree at $x=y=p$. For two fixed points $p,p'$, the common values of these slices agree, as seen by evaluating $G(p,p')$. Denote this unique value by $q$. It is itself fixed by $D$; in particular,
\[
 F(q,q)=q,\qquad G(q,y)=G(x,q)=q.
\]
In an affine coordinate centered at $q$, we have $F(0,0)=0$, $G(0,y)=G(x,0)=0$. Write $G(x,z)=b_n(x)z^n+O(z^{n+1})$, $n\ge1$, $b_n\not\equiv0$, $b_n(0)=0$, with entire $b_n$. If the order of $F$ at the origin is $d$, then in \eqref{ext:R} the left side has order in $z$ equal to $n$ (since $b_n(F)\not\equiv0$), and the right side has order at least $dn$. Hence $d=1$. Denote the linear part of $F$ by $\lambda x+\mu y$. Comparing coefficients of $z^n$ gives
\begin{equation}\label{ext:bn}
 b_n(F(x,y))=\lambda b_n(x)+\mu b_n(y).
\end{equation}
Both coefficients are nonzero: otherwise differentiation with respect to the missing variable would contradict essential dependence of $F$ and nonconstancy of $b_n$. Let $b_n(t)=Ct^r+O(t^{r+1})$, $C\ne0$, $r\ge1$. Comparing the lowest-degree parts gives $(\lambda x+\mu y)^r=\lambda x^r+\mu y^r$. For $r\ge2$ there is a nonzero mixed term on the left, so $r=1$. Hence $h=b_n$ is a regular coordinate at the origin. In this coordinate $F=\lambda x+\mu y$; differentiating both distributive identities twice shows that normalized $G$ is separately affine. The absorbing origin gives $G=kxy$, $k\ne0$ in coordinate $h$. In the original translated coordinate we have the entire identity
\[
 h(G(x,y))=k h(x)h(y).
\]
For generic $y$ this is a semiconjugacy of $t\mapsto G(t,y)$ to multiplication by $kh(y)\ne0$. Lemma~\ref{ext:semiconj} gives affineness of the generic slice; similarly for the other argument. By the identity theorem $G$ is separately affine in the original translated coordinate, and the absorbing origin gives $G=k_0xy$, $k_0\ne0$. Distributivity means $F(tx,ty)=tF(x,y)$, so entire $F$ is linear: $F=\lambda_0x+\mu_0y$, $\lambda_0\mu_0\ne0$. This is family C with $m=n=1$; $\lambda_0+\mu_0\ne1$ since the diagonal of the original $F$ was not the identity.

\par\medskip\noindent\textit{The case in which $D$ has no fixed points.}\par\smallskip
If $D^2\equiv\id$, then $D$ is an entire automorphism of the plane, hence affine; any nonidentity affine involution has a fixed point. Thus $D^2\not\equiv\id$. If $D^2$ had a fixed point, applying the first argument of the preceding case to $D^2$ (which also commutes with both families of slices of $G$) would give one value $q$ on all slices through fixed points of $D^2$, in particular $D^2(q)=q$ and $G(q,q)=q$. The point $D(q)$ is also fixed by $D^2$. But then
\[
 D(q)=D(G(q,q))=G(D(q),q)=q,
\]
a contradiction. Thus $D^2$ has no fixed points. Lemma~\ref{lem:iterate} gives $D(t)=t+\beta$, $\beta\ne0$. From \eqref{ext:diagonalcomm}, every slice $f$ of operation $G$ commutes with translation $t\mapsto t+\beta$. Hence the slices also preserve operation $\widehat F=F-\beta$, which satisfies $\widehat F(t,t)=t$. It suffices to treat the identity-diagonal case and then return to $F$.

\par\medskip\noindent\textit{The identity diagonal, without assuming a common idempotent}\par\smallskip

Suppose $F(t,t)=t$. No common idempotent is assumed here. We show that $G$ is separately affine in the original coordinate. For each generic slice $f$ of operation $G$, we have \eqref{ext:endomorphism}. Differentiation with respect to $x$ on the diagonal and cancellation of $f'$ give $a(f(t))=a(t)$, where $a(t)=F_x(t,t)$. Taking $f(t)=G(t,z)$ and differentiating with respect to $z$ yields $a'(G(t,z))G_y(t,z)=0$, i.e., $a$ is constant. Thus
\[
 F_x(t,t)=\alpha,\qquad F_y(t,t)=1-\alpha.
\]

\par\medskip\noindent\textit{The case $\alpha(1-\alpha)\ne0$.}\par\smallskip
Put $A(t)=F_{xx}(t,t)$. Differentiating \eqref{ext:endomorphism} twice with respect to $x$ on the diagonal gives
\[
 \alpha(1-\alpha)f''=Af'-(A\circ f)(f')^2.
\]
Since $A$ is entire, choose entire $h$ with $h'(t)=\exp\int A(t)/(\alpha(1-\alpha))\,dt$. Then $h'\ne0$ and the preceding identity gives $(h\circ f)''=(h''/h')(h\circ f)'$. Hence $(h\circ f)'/h'$ is constant, i.e., $h\circ f=C_fh+D_f$, $C_f\ne0$ for nonconstant $f$. By Lemma~\ref{ext:semiconj} the slice $f$ is affine. This holds for both families of slices of $G$.

\par\medskip\noindent\textit{The case $\alpha=1$ or $\alpha=0$.}\par\smallskip
It suffices to consider $\alpha=1$: interchanging the arguments of $F$ preserves both distributive identities. Since $F\not\equiv x$, we have an expansion
\[
 F(t,t+w)=t+A_j(t)w^j+O(w^{j+1}),\qquad j\ge2,
 \quad A_j\not\equiv0,
\]
with entire $A_j$. Comparing the coefficient of $w^j$ in \eqref{ext:endomorphism} for $(x,y)=(t,t+w)$ gives $A_j(f(t))f'(t)^{j-1}=A_j(t)$. For the two families of slices this means
\begin{equation}\label{ext:powerdiff}
 A_j(G)G_x^{j-1}=A_j(x),\qquad A_j(G)G_y^{j-1}=A_j(y).
\end{equation}
Let $p$ be any zero of $A_j$. Choose $y_0$ with $A_j(y_0)\ne0$. The second identity in \eqref{ext:powerdiff} at $x=p$ gives $A_j(G(p,y_0))\ne0$. From the first at $y=y_0$ it follows that the zero order of $A_j$ at $p$ is divisible by $j-1$. Thus there is a globally entire function $a$ with $a^{j-1}=A_j$. For completeness, local roots off the discrete zero set continue along paths, and monodromy about each zero is trivial by the divisibility of its order. Every loop in the plane minus a discrete set is generated by finitely many such loops, and the root extends across the zeros. Let $h'=a$, with $h$ entire. From \eqref{ext:powerdiff} we have
\[
 a(G)G_x=\zeta a(x),\qquad a(G)G_y=\eta a(y),\qquad
 \zeta^{j-1}=\eta^{j-1}=1.
\]
The multipliers are constant: factoring the difference of $(j-1)$-th powers into holomorphic factors, one factor must vanish identically. Integration gives
\[
 h(G(x,y))=\zeta h(x)+\eta h(y)+C.
\]
Again Lemma~\ref{ext:semiconj} shows that generic slices of $G$ are affine in both arguments.

Thus for the identity diagonal, $G=kxy+bx+cy+d$ in the original coordinate, since $G_{xx}=G_{yy}=0$ first on an open set and then everywhere. If $k=0$, then $bc\ne0$; the slices $f_z(t)=bt+cz+d$ for varying $z$ and their inverses generate all translations. These preserve $F$ (the inverse of an affine map preserves $F$ if the original does). Hence $F_x+F_y=1$, i.e., $F=x+\varphi(x-y)$, with $\varphi$ entire. Preservation of $F$ by the slices is equivalent to \eqref{ext:resonance}. This is A.

If $k\ne0$, the right slices have the form
\[
 f_z(t)=(kz+b)(t+c/k)+d-bc/k.
\]
The compositions $f_z\circ f_{z_0}^{-1}$ for generic parameters are homotheties with common center $s=d-bc/k$; their multipliers $(kz+b)/(kz_0+b)$ range over an open set. By the identity theorem we obtain
\[
 F(s+\tau x,s+\tau y)=s+\tau(F(s+x,s+y)-s)
\]
for all $\tau$. Holomorphicity at $(s,s)$ and comparison of degrees show that $F(s+x,s+y)-s$ is linear. The identity diagonal means its coefficients sum to one, so in the original coordinate $F=\lambda x+(1-\lambda)y$. Essential dependence gives $\lambda\notin\{0,1\}$. This is B.

Finally, return to the case $D(t)=t+\beta$, $\beta\ne0$. For $\widehat F=F-\beta$ we have just proved that $G=kxy+bx+cy+d$ is separately affine. Commutation with the two translations in \eqref{ext:diagonalcomm} gives $k=0$, $b=c=1$. Hence $\widehat F=x+\varphi_0(x-y)$ and $F=x+\varphi(x-y)$ with $\varphi=\varphi_0+\beta$. This gives A. All cases of an entire first operation have been exhausted.

\medskip
\begin{proof}[Completion of the proof of Theorem~\ref{ext:classification}]
If the polar divisor of $F$ is nonempty, the symmetry algebra and rational form were analyzed. If it is empty, $F$ is entire and the diagonal was analyzed. Both branches of the proof give A, B, or C. The converse is checked directly: in A the slices of $G$ are affine transformations, and preservation of $F$ is precisely \eqref{ext:resonance}; in B every affine slice preserves a linear operation whose coefficients sum to 1. In C homogeneity of $F$ and \eqref{ext:power} give both identities. In all three cases the parameter conditions ensure precisely the essential dependence of both operations. For a nonaffine change in A, rationality of $\varphi$ is required, so the two inverse changes give rational functions; for an affine change meromorphicity is immediate. In B and C all functions are rational.
\end{proof}

\par\medskip\noindent\textit{Refinements of the list and analytic complexity}\par\smallskip

\begin{corollary}\label{ext:monomial}
In family C, if $\max(|m|,|n|)>1$, then
\[
 F(u,v)=A u^{1-q}v^q,\qquad q\in\mathbb Z\setminus\{0,1\},
 \quad A^{m-1}=A^{n-1}=1,\quad A\ne0.
\]
If $m=n=1$, then $r$ is arbitrary subject to the restrictions of the theorem. If $m,n\in\{-1,1\}$ and one exponent equals $-1$, the remaining condition is $r(1/t)=1/r(t)$.
\end{corollary}
\begin{proof}
For an exponent $j$ with $|j|>1$, equality $r(t^j)=r(t)^j$ means that the union of the zero and pole sets of $r$ in $\CC^*$ is completely invariant under $t\mapsto t^j$. Every value in $\CC^*$ has $|j|$ distinct preimages, so no nonempty finite completely invariant set is possible. Thus $r(t)=At^q$. Substitution gives the stated conditions. The cases with exponents $\pm1$ follow directly from \eqref{ext:power}.
\end{proof}

In family A, if at least one of $b,c$ is not a root of unity, then $\varphi(t)=\gamma t$ by comparing Laurent coefficients at zero in \eqref{ext:resonance}. If both are roots of unity and $l$ is the least common multiple of their orders, then $\varphi(t)=t\psi(t^l)$ with $\psi$ meromorphic on $\CC$. Indeed, only powers $j\equiv1\pmod l$ may occur in the Laurent series; $\varphi(t)/t$ is invariant under rotations of order $l$ and descends meromorphically through $t\mapsto t^l$, including at $t=0$. If $\varphi$ is rational, then $\psi$ is rational.

\begin{corollary}\label{ext:complexityprofile}
For every pair in Theorem~\ref{ext:classification}, the distributing operation has analytic complexity one, and the first operation has complexity at most two. Precisely two complexity profiles are possible: $(1,1)$ and $(2,1)$.
\end{corollary}
\begin{proof}
Analytic complexity is considered at a generic regular germ; it is invariant under independent invertible one-variable gauge transformations, in particular under M\"obius conjugations. In A, $G$ is affine in both arguments. In B it has the form $k(x+c/k)(y+b/k)+d-bc/k$, so it has complexity one: the product of two one-variable functions is reduced to a sum by logarithms at a generic regular point. In C, $G=\kappa x^my^n$ has the same complexity. Membership in the principal class excludes complexity zero. For $F$ in A, the expression $x+\varphi(x-y)$ has complexity at most two by definition; in B $F$ is linear; in C on a generic regular domain we may write $\log F=\log x+\log r(y/x)$, where the ratio $y/x$ has complexity one. Thus complexity is at most two here as well. As an example of profile $(2,1)$ take $F=x+e^{x-y}$, $G=x+y$. Both identities hold; for $w=x-y$ we have $F_x/F_y=-1-e^{-w}$. The function $\log(-1-e^{-w})$ has a second derivative in $w$ that is not identically zero, hence $(\log(F_x/F_y))_{xy}\not\equiv0$. The complexity-one criterion (the differential identity in Lemma~\ref{new:complexity}) excludes that class for $F$. The ordinary pair of addition and multiplication gives profile $(1,1)$.
\end{proof}

\begin{proposition}[Exact characterization of complexity one]\label{ext:exactprofile}
In family A, $F$ has complexity one if and only if $\varphi$ is affine. In B, the complexity of $F$ is always one. In C, $F$ has complexity one precisely in the following cases:
\[
 r(t)=At^q\ (q\in\mathbb Z\setminus\{0,1\}),\qquad
 r(t)=A(t+B),\qquad r(t)=\frac{At}{1+Bt},
 \quad AB\ne0
\]
(in the first formula only $A\ne0$ is required). All formulas retain the distributivity restrictions of the theorem.
\end{proposition}
\begin{proof}
In A, the ratio $F_x/F_y=-(1+\varphi')/\varphi'$ depends only on $w=x-y$. The complexity-one criterion means that the logarithm of this ratio is affine in $w$. Hence $\varphi'(w)=-1/(1+C e^{aw})$, $C\ne0$. If $a\ne0$, the right side has simple poles with nonzero residues, impossible for the derivative of a globally meromorphic function $\varphi$. Thus $a=0$ and $\varphi$ is affine. The converse is immediate.

In C, set $t=y/x$ and $R(t)=r(t)/r'(t)-t=F_x/F_y$. The criterion means $(t(\log R)')'=0$. Consequently $R(t)=Ct^j$, $C\ne0$, $j\in\mathbb Z$ (integrality follows from rationality of $R$). Thus
\[
 \frac{r'}r=\frac{1}{t+Ct^j}.
\]
For $j=1$ we obtain $r(t)=At^q$, $q\in\mathbb Z\setminus\{0,1\}$. For $j\ne1$, integration gives $r(t)=A(t^{1-j}+C)^{1/(1-j)}$. All roots of $t^{1-j}=-C$ in $\CC^*$ are simple. Rationality of $r$ requires an integer order at each such point, i.e., $1/(1-j)\in\mathbb Z$. Hence $j=0$ or $j=2$; these give the other two formulas (after renaming constants). Each of the three formulas directly satisfies the criterion.
\end{proof}

\begin{remark}[An example with no common finite idempotent]
The pair
\[
 F(x,y)=\frac{x^3}{y^2},\qquad G(x,y)=\frac{2x^2}{y}
\]
belongs to C ($r(t)=t^{-2}$, $m=2$, $n=-1$). Both operations belong to the principal class and are noncommutative and nonassociative: for a monomial operation $A x^a y^b$ with nonzero integers $a,b$, associativity requires $a^2=a$, $b^2=b$, i.e., $a=b=1$. For $t\ne0$ we have $F(t,t)=t$, $G(t,t)=2t$, whereas at $t=0$ both functions have an indeterminacy point. Thus there are no common finite ordinary idempotents. This example shows why the global list extends beyond the classification of germs at a common idempotent.
\end{remark}

The global theorem concerns single-valued meromorphic functions. It does not assert a classification of arbitrary multivalued distributive pairs. For those pairs, the next task is to study local symmetry algebras, their continuation, and their monodromy.

\vspace{2ex}

{\it Clarifications to the cited works}  

\vspace{2ex}

Theorems~1 and 4 of \cite{Beloshapka2016} describe all algebraic functions of complexity one under three independent gauge transformations. These are precisely the results used above; the new question addressed here is the passage from associativity to a single common coordinate. Three inaccuracies in that paper are noted below.
\begin{enumerate}
\item In the elliptic addition formula on p.~2, the denominator $4(u-v)$ must be replaced by $4(u-v)^2$. \item In Proposition~5 and its proof on pp.~4--5, the homothety formula should be $\wp_{k\Lambda}(t)=k^{-2}\wp_\Lambda(t/k)$. \item A substantial clarification of Proposition~5: finite-valuedness of an algebraic change requires not lattice inclusion but finiteness of the relevant coset set, i.e., commensurability up to homothety (Proposition~\ref{new:isog}). For example, $\Lambda_1=\mathbb Z+i\mathbb Z$ and $\Lambda_2=\mathbb Z+2i\mathbb Z$ are commensurable but not homothetic (the first is invariant under multiplication by $i$, the second is not). The change $\wp_{\Lambda_2}\circ\wp_{\Lambda_1}^{-1}$ is algebraic and conjugates the corresponding operations. Thus under multivalued algebraic gauge transformations the correct invariant is the isogeny class, rather than the isomorphism class of elliptic curves. The modular equivalence relation on the upper half-plane must be replaced by that defined by $\operatorname{GL}_2^+(\mathbb Q)$. Its classes are countable and dense; this quotient is not an ordinary complex orbifold.

In connection with the local lists in \cite[\S\,4]{Beloshapka}, we note several corrections. They do not affect the above classification of the principal class of two-sided distributive pairs.

\item For $F=0$ in Assertion~14 and Corollary~15, two-sided distributivity is equivalent to $G(0,y)=G(x,0)=0$. The correct formula is therefore $G(x,y)=xyH(x,y)$ with arbitrary holomorphic $H$, rather than merely $G=kxy$ with constant $k$. For example, $G=x^2y^2$ is distributive over the zero operation but not associative: $G(G(x,y),z)=x^4y^4z^2$, whereas $G(x,G(y,z))=x^2y^4z^4$. Accordingly, in the remark following Corollary~15, the exceptions to automatic associativity of $G$ should include $F=0$. Our setting excludes this case by requiring both operations to be nonconstant.

\item In Corollary~15, for $F=x$ or $F=y$ one should write $G=f(x,y)$, an arbitrary holomorphic function of two variables with $f(0,0)=0$, instead of the printed $G=f(xy)$. For instance, the pair $(F,G)=(x,x+y)$ satisfies both distributive laws.

\item In Theorem~16, for $G=y$ the condition $F(t,t)=t$, written there as $F=y+(x-y)f(x,y)$, pertains to right distributivity. The corresponding line should be labeled $(R)$ instead of $(L)$; left distributivity for $G=y$ holds identically.
\end{enumerate}

\section{Conclusions}

For globally meromorphic laws, M\"obius conjugation gives two types; for algebraic functions, diagonal algebraic conjugation gives additive and multiplicative classes and elliptic isogeny classes. Allowing singular analytic conjugations in the sense of compatible regular germs reduces all weakly associative laws in the principal class to addition. For distributive pairs with a common idempotent, a complete local normalization without assuming associativity has been obtained; the general global normalization of meromorphic pairs is given in Theorem~\ref{ext:classification}. In the globally meromorphic setting, the distributing operation is always rational. In the settings classified here, the possible analytic complexity profiles are exhausted by $(1,1)$ and $(2,1)$. The complete additive coordinate is unique up to an affine change; the additive correspondence has been described, and its nonemptiness alone does not ensure weak associativity. The problem of distributive pairs in the general multivalued setting remains open. Associativity and distributivity of multidimensional binary laws have not been treated here either.

\vspace{2ex}

The author used ChatGPT in preparing this article.

\end{document}